\documentclass[10pt,oneside,a4paper,reqno]{amsart}
\usepackage{amsmath,amssymb,xcolor}
\usepackage[no-math]{fontspec}
\usepackage[unicode,colorlinks=true,linkcolor=ink,citecolor=ink,urlcolor=ink,
pdftitle={A Proof of the Codenotti–Santos Conjecture on the Three-Dimensional Flatness Constant},pdfauthor={Xinyue Liu}]{hyperref}
\definecolor{ink}{RGB}{22,59,79}
\DeclareMathSizes{9}{10}{7}{5}
\newcommand{\toprule}{\hline\noalign{\smallskip}}
\newcommand{\midrule}{\noalign{\smallskip}\hline\noalign{\smallskip}}
\newcommand{\bottomrule}{\noalign{\smallskip}\hline}
\newcommand{\R}{\mathbb R}
\newcommand{\Z}{\mathbb Z}
\newcommand{\Flt}{\operatorname{Flt}}
\newcommand{\vol}{\operatorname{vol}}
\newcommand{\conv}{\operatorname{conv}}
\newcommand{\cone}{\operatorname{cone}}
\newcommand{\tr}{\operatorname{tr}}
\newcommand{\ints}{\operatorname{int}}

\newcommand{\bb}{\mathbf{1}}

\newcommand{\cE}{\mathcal E}

\newcommand{\adj}{\operatorname{adj}}
\newcommand{\vertx}{\operatorname{vert}}

\newcommand{\ink}[1]{}
\newcommand{\lab}[3]{\put(#1,#2){\makebox(0,0){\small #3}}}
\theoremstyle{plain}
\newtheorem{thm}{Theorem}
\newtheorem{prop}{Proposition}[section]
\newtheorem{lem}[prop]{Lemma}
\newtheorem{cor}[prop]{Corollary}
\theoremstyle{definition}

\newtheorem{ex}[prop]{Example}
\theoremstyle{remark}

\numberwithin{equation}{section}
\makeatletter
\newenvironment{contacttable}{\par\medskip\noindent
  \begin{minipage}{\linewidth}\def\@captype{table}}
  {\end{minipage}\par}
\def\ps@headings{%
 \def\@oddhead{\footnotesize\itshape The Codenotti--Santos conjecture on lattice width\hfil\normalfont\small\thepage}
 \let\@evenhead\@oddhead\def\@oddfoot{}\def\@evenfoot{}}
\makeatother
\begin{document}
\title[The Codenotti--Santos conjecture on lattice width]{A Proof of the Codenotti--Santos Conjecture on the Three-Dimensional Flatness Constant}
\author{Xinyue Liu}
\address{Tsinghua University, Beijing, China}
\subjclass[2020]{Primary 52C07, Secondary 52A40, 11H06}
\keywords{Lattice width, hollow convex bodies, flatness constant, empty lattice polytopes}
\begin{abstract}
The flatness constant in dimension three is $2+\sqrt2$. Thus the hollow tetrahedron constructed by Codenotti and Santos has the largest possible lattice width, as they conjectured. We also prove that every inclusion-maximal hollow convex body of width greater than $1970/577$ is a tetrahedron containing exactly four lattice points, one in the relative interior of each facet.

The proof proceeds by varying the supporting planes at prescribed lattice points. For a tetrahedron we construct a deformation that preserves the four incidences even when the points are coplanar. At a hypothetical extremum above the conjectured bound, any three independent directions of minimum width would form a lattice basis. Together with the deformation this forces six minimum directions, whose incidences with the edges lead to two explicit width estimates.

For five or more facets the proof is computer-assisted. We reduce the problem to 52 configurations of lattice points. Sections forced by a lower bound on width restrict the supporting planes, and these restrictions in turn give upper bounds on width. The accompanying subdivisions allow all comparisons to be made with integers.
\end{abstract}
\maketitle
\section{Introduction}
\label{s:intro}

The tetrahedron
\[
                 x,y,z\ge0,\qquad x+y+z\le3
\]
contains no lattice point in its interior. Indeed, three positive integers already sum to at least three. Yet in every lattice direction the tetrahedron has width at least three. Codenotti and Santos found that by changing the shape of the tetrahedron one can increase this minimum width to $2+\sqrt2$. We prove that no convex body with lattice-free interior can do better.

A \emph{convex body} is a compact convex set with nonempty interior. It is \emph{hollow} if its interior is disjoint from the integer lattice. For a body $K\subset\R^3$ put
\[
 w_u(K)=\max_{x\in K}u\cdot x-\min_{x\in K}u\cdot x,\qquad
 w(K)=\min_{u\in\Z^3\setminus\{0\}}w_u(K).
\]
For a primitive $u$, the unit of measurement in $w_u$ is the distance between consecutive planes $u\cdot x=k$, $k\in\Z$. The minimum exists, since an inscribed ball of radius $r$ gives $w_u(K)\ge 2r\|u\|$. For instance, on the tetrahedron above, $w_u$ is three times the range of the four integers $0,u_1,u_2,u_3$. The flatness constant $\Flt(3)$ is the supremum of $w(K)$ over hollow convex bodies in $\R^3$.

\begin{thm}\label{main}
Every hollow convex body in $\R^3$ has lattice width at most $2+\sqrt2$, and the bound is attained. Thus
\[
                         \Flt(3)=2+\sqrt2 .
\]
\end{thm}

Khinchin's flatness theorem \cite{Kh} gives a finite bound in each fixed dimension. In dimension one it equals one. Hurkens \cite{Hur} proved that the planar constant is $1+2/\sqrt3$. Theorem~\ref{main} resolves the conjecture of Codenotti and Santos \cite[Theorem 1.1 and Conjecture 1.2]{CS}. Averkov, Codenotti, Macchia and Santos \cite[Corollary 1.3 and Theorem 5.2]{ACMS} proved strict local maximality of the Codenotti--Santos tetrahedron and obtained the global bound $\Flt(3)<3.972$.

Must every hollow body of nearly maximal width lie in a hollow tetrahedron? The next theorem gives an affirmative answer on a short interval. Throughout the paper put
\[
             W=2+\sqrt2,\qquad B=\frac{1970}{577},\qquad L=\frac{19}{7}.
\]
The rational number $B$ lies strictly below $W$, since $2\cdot577^2-816^2=2$. It allows us to separate the geometric argument at the sharp constant from a finite calculation with rational inequalities. The number $L$ will bound chord lengths in primitive lattice directions.

\begin{thm}\label{gap}
Every inclusion-maximal hollow convex body in $\R^3$ of width greater than $B$ is a tetrahedron. It contains exactly four lattice points, one in the relative interior of each facet.
\end{thm}

\subsection{Changing the number of facets}
We call a lattice point in the relative interior of a facet a \emph{mark}. One can enlarge a hollow body of width greater than $B$ to a bounded hollow polytope with a mark on each facet. The marks have distinct parities, so there are at most eight facets. If there is any lattice point besides the chosen marks, we can split a facet at an arbitrarily small cost in width. We can therefore look for a counterexample to Theorem~\ref{main} with as many facets as possible and with the marks as its only lattice points.

In the case of four facets we prove that above $W$ one can always gain a facet, even when the four marks are the only lattice points of the tetrahedron.

\begin{thm}\label{tet}
Let $\lambda\ge W$. If a hollow tetrahedron of width greater than $\lambda$ has a mark on every facet, there exists a bounded hollow polytope of width greater than $\lambda$ with at least five facets and a mark on every facet.
\end{thm}

We say that a full-dimensional polytope $K$ has \emph{contact set} $P$ if it is hollow, $P=K\cap\Z^3$, and $P$ consists of exactly one mark on each facet. Thus no lattice point lies on a face of smaller dimension.

\begin{thm}\label{finite}
If $K$ has contact set $P$ with $|P|\ge5$, then $w(K)\le B$.
\end{thm}

Theorem~\ref{finite} and the splitting argument force a polytope of width greater than $B$ with a mark on each facet to be a tetrahedron. Above $W$, Theorem~\ref{tet} then contradicts this conclusion. We complete both deductions at the end of Section~\ref{s:finish}.

\subsection{Four facets}
Averkov, Codenotti, Macchia and Santos \cite[Theorem 5.4]{ACMS} proposed studying an inscribed empty lattice polytope obtained by choosing one mark per facet. They proved a volume bound of $22/3$ for the full-dimensional polytope of marks in a maximizer. Four marks, however, might lie in a plane, in which case the inscribed polygon is a unimodular square. The volume of its convex hull gives no control on the shape of the tetrahedron.

We keep the marks fixed, using integral shears that fix their plane pointwise to recover compactness in the coplanar case. After any small linear deformation of the tetrahedron a translation and a homothety restore all four incidences. For a rank-one deformation the scale factor is fractional linear in the parameter. If this factor has a local maximum, it must be constant. This simple observation gives information even at tetrahedra where several directions attain the width and the width function need not be differentiable.

The main arithmetic step is to show that above $W$ any independent triple of minimum directions is a lattice basis. When the index is two, opposite edges determine a family of planar sections. The competition between consecutive sections gives precisely the expression
\[
                         \frac{2(1+x)}{1+x^2}\le1+\sqrt2.
\]
At a suitable extremum the minimum directions must then be the six differences of four linear forms, up to sign. Their extrema on the four vertices must contain one of two incidence patterns. In each case we locate four lattice points near the centroid and show that one must be interior. One of the two estimates uses a finite calculation with $4\times4$ integer matrices.

\subsection{Five to eight facets}
Two finite sets of lattice points are equivalent if an affine lattice automorphism takes one onto the other. A bound on chord lengths and an enumeration of empty lattice tetrahedra leave 52 candidates for $P$ up to equivalence. Fixing the contacts still leaves two real parameters for each supporting plane. For six marks this already gives a twelve-dimensional problem.

First enclose the unknown body by a union of polytopes. If its width exceeds $B$, it must meet certain sections of this union. The sections restrict the possible supporting planes. The new planes in turn improve the enclosure. When these estimates no longer suffice, we cut the range of a single supporting plane in two and prove the bound on both parts. The integer calculations in this proof can be checked using the accompanying supplement.

Four of the 52 sets illustrate why the supporting planes pose a difficulty. Write $ijk=(i,j,k)$ for binary triples and $Q=\{0,1\}^3\setminus\{111\}$. The sets are
\begin{equation}\label{eq:four}
 \begin{aligned}
 P_{\rm pr}&=Q\setminus\{011\}, & P_{\rm oct}&=Q\setminus\{000\},\\
 P_7&=Q,                   & P_8&=Q\cup\{(-1,1,1)\}.
 \end{aligned}
\end{equation}
Thus deleting one more vertex gives either a triangular prism or an octahedron, according as the two deleted vertices were adjacent or opposite. To obtain the last set, move $111$ along its edge through $011$ and continue one more step.

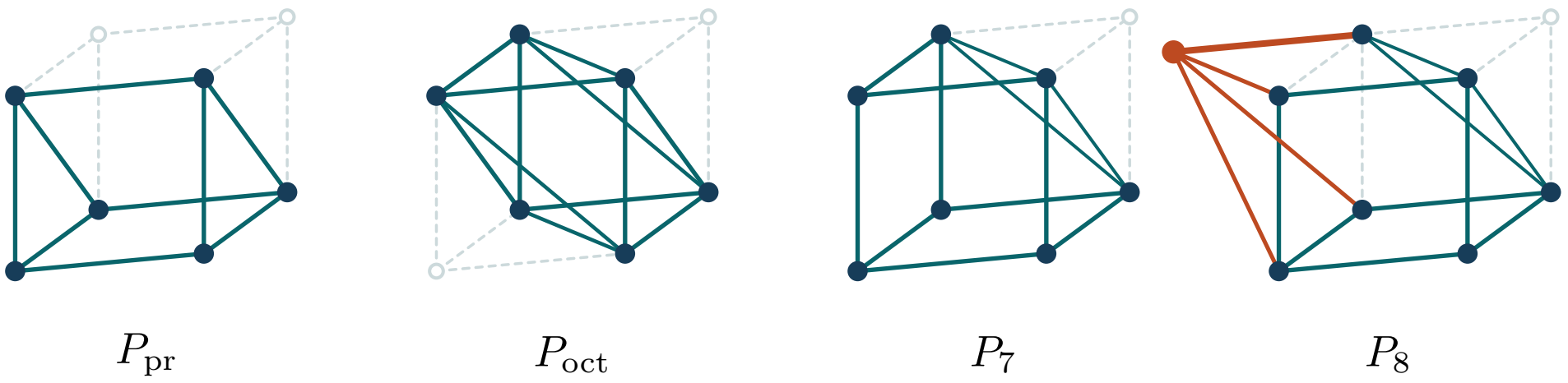
\begin{figure}[ht]
\centering
\begin{picture}(381,97)
\put(0,0){\ink{1 J 1 j [] 0 d
.80 .85 .86 RG 0.65 w [1.5 1.5] 0 d 18 30 m 18 70 l S 
.80 .85 .86 RG 0.65 w [1.5 1.5] 0 d 18 30 m 37 44 l S 
.80 .85 .86 RG 0.65 w [1.5 1.5] 0 d 18 30 m 61 34 l S 
.80 .85 .86 RG 0.65 w [1.5 1.5] 0 d 18 70 m 37 84 l S 
.80 .85 .86 RG 0.65 w [1.5 1.5] 0 d 18 70 m 61 74 l S 
.80 .85 .86 RG 0.65 w [1.5 1.5] 0 d 37 44 m 37 84 l S 
.80 .85 .86 RG 0.65 w [1.5 1.5] 0 d 37 44 m 80 48 l S 
.80 .85 .86 RG 0.65 w [1.5 1.5] 0 d 37 84 m 80 88 l S 
.80 .85 .86 RG 0.65 w [1.5 1.5] 0 d 61 34 m 61 74 l S 
.80 .85 .86 RG 0.65 w [1.5 1.5] 0 d 61 34 m 80 48 l S 
.80 .85 .86 RG 0.65 w [1.5 1.5] 0 d 61 74 m 80 88 l S 
.80 .85 .86 RG 0.65 w [1.5 1.5] 0 d 80 48 m 80 88 l S 
.035 .395 .42 RG 1 w [] 0 d 18 30 m 18 70 l S 
.035 .395 .42 RG 1 w [] 0 d 18 30 m 37 44 l S 
.035 .395 .42 RG 1 w [] 0 d 18 30 m 61 34 l S 
.035 .395 .42 RG 1 w [] 0 d 18 70 m 61 74 l S 
.035 .395 .42 RG 1 w [] 0 d 37 44 m 80 48 l S 
.035 .395 .42 RG 1 w [] 0 d 61 34 m 61 74 l S 
.035 .395 .42 RG 1 w [] 0 d 61 34 m 80 48 l S 
.035 .395 .42 RG 1 w  18 70 m 37 44 l S 
.035 .395 .42 RG 1 w  61 74 m 80 48 l S 
.09 .24 .35 rg 20.3 30 m 20.3 31.27 19.27 32.3 18 32.3 c 16.73 32.3 15.7 31.27 15.7 30 c 15.7 28.73 16.73 27.7 18 27.7 c 19.27 27.7 20.3 28.73 20.3 30 c f
.09 .24 .35 rg 20.3 70 m 20.3 71.27 19.27 72.3 18 72.3 c 16.73 72.3 15.7 71.27 15.7 70 c 15.7 68.73 16.73 67.7 18 67.7 c 19.27 67.7 20.3 68.73 20.3 70 c f
.09 .24 .35 rg 39.3 44 m 39.3 45.27 38.27 46.3 37 46.3 c 35.73 46.3 34.7 45.27 34.7 44 c 34.7 42.73 35.73 41.7 37 41.7 c 38.27 41.7 39.3 42.73 39.3 44 c f
.80 .85 .86 rg 38.94 84 m 38.94 85.071 38.071 85.94 37 85.94 c 35.929 85.94 35.06 85.071 35.06 84 c 35.06 82.929 35.929 82.06 37 82.06 c 38.071 82.06 38.94 82.929 38.94 84 c f
1 1 1 rg 38.18 84 m 38.18 84.652 37.652 85.18 37 85.18 c 36.348 85.18 35.82 84.652 35.82 84 c 35.82 83.348 36.348 82.82 37 82.82 c 37.652 82.82 38.18 83.348 38.18 84 c f
.09 .24 .35 rg 63.3 34 m 63.3 35.27 62.27 36.3 61 36.3 c 59.73 36.3 58.7 35.27 58.7 34 c 58.7 32.73 59.73 31.7 61 31.7 c 62.27 31.7 63.3 32.73 63.3 34 c f
.09 .24 .35 rg 63.3 74 m 63.3 75.27 62.27 76.3 61 76.3 c 59.73 76.3 58.7 75.27 58.7 74 c 58.7 72.73 59.73 71.7 61 71.7 c 62.27 71.7 63.3 72.73 63.3 74 c f
.09 .24 .35 rg 82.3 48 m 82.3 49.27 81.27 50.3 80 50.3 c 78.73 50.3 77.7 49.27 77.7 48 c 77.7 46.73 78.73 45.7 80 45.7 c 81.27 45.7 82.3 46.73 82.3 48 c f
.80 .85 .86 rg 81.94 88 m 81.94 89.071 81.071 89.94 80 89.94 c 78.929 89.94 78.06 89.071 78.06 88 c 78.06 86.929 78.929 86.06 80 86.06 c 81.071 86.06 81.94 86.929 81.94 88 c f
1 1 1 rg 81.18 88 m 81.18 88.652 80.652 89.18 80 89.18 c 79.348 89.18 78.82 88.652 78.82 88 c 78.82 87.348 79.348 86.82 80 86.82 c 80.652 86.82 81.18 87.348 81.18 88 c f
.80 .85 .86 RG 0.65 w [1.5 1.5] 0 d 114 30 m 114 70 l S 
.80 .85 .86 RG 0.65 w [1.5 1.5] 0 d 114 30 m 133 44 l S 
.80 .85 .86 RG 0.65 w [1.5 1.5] 0 d 114 30 m 157 34 l S 
.80 .85 .86 RG 0.65 w [1.5 1.5] 0 d 114 70 m 133 84 l S 
.80 .85 .86 RG 0.65 w [1.5 1.5] 0 d 114 70 m 157 74 l S 
.80 .85 .86 RG 0.65 w [1.5 1.5] 0 d 133 44 m 133 84 l S 
.80 .85 .86 RG 0.65 w [1.5 1.5] 0 d 133 44 m 176 48 l S 
.80 .85 .86 RG 0.65 w [1.5 1.5] 0 d 133 84 m 176 88 l S 
.80 .85 .86 RG 0.65 w [1.5 1.5] 0 d 157 34 m 157 74 l S 
.80 .85 .86 RG 0.65 w [1.5 1.5] 0 d 157 34 m 176 48 l S 
.80 .85 .86 RG 0.65 w [1.5 1.5] 0 d 157 74 m 176 88 l S 
.80 .85 .86 RG 0.65 w [1.5 1.5] 0 d 176 48 m 176 88 l S 
.035 .395 .42 RG 1 w [] 0 d 114 70 m 133 84 l S 
.035 .395 .42 RG 1 w [] 0 d 114 70 m 157 74 l S 
.035 .395 .42 RG 1 w [] 0 d 133 44 m 133 84 l S 
.035 .395 .42 RG 1 w [] 0 d 133 44 m 176 48 l S 
.035 .395 .42 RG 1 w [] 0 d 157 34 m 157 74 l S 
.035 .395 .42 RG 1 w [] 0 d 157 34 m 176 48 l S 
.035 .395 .42 RG 1 w  114 70 m 133 44 l S 
.035 .395 .42 RG 1 w  157 74 m 176 48 l S 
.035 .395 .42 RG 0.85 w  114 70 m 157 34 l S 
.035 .395 .42 RG 0.85 w  133 44 m 157 34 l S 
.035 .395 .42 RG 0.85 w  133 84 m 157 74 l S 
.035 .395 .42 RG 0.85 w  133 84 m 176 48 l S 
.80 .85 .86 rg 115.94 30 m 115.94 31.071 115.071 31.94 114 31.94 c 112.929 31.94 112.06 31.071 112.06 30 c 112.06 28.929 112.929 28.06 114 28.06 c 115.071 28.06 115.94 28.929 115.94 30 c f
1 1 1 rg 115.18 30 m 115.18 30.652 114.652 31.18 114 31.18 c 113.348 31.18 112.82 30.652 112.82 30 c 112.82 29.348 113.348 28.82 114 28.82 c 114.652 28.82 115.18 29.348 115.18 30 c f
.09 .24 .35 rg 116.3 70 m 116.3 71.27 115.27 72.3 114 72.3 c 112.73 72.3 111.7 71.27 111.7 70 c 111.7 68.73 112.73 67.7 114 67.7 c 115.27 67.7 116.3 68.73 116.3 70 c f
.09 .24 .35 rg 135.3 44 m 135.3 45.27 134.27 46.3 133 46.3 c 131.73 46.3 130.7 45.27 130.7 44 c 130.7 42.73 131.73 41.7 133 41.7 c 134.27 41.7 135.3 42.73 135.3 44 c f
.09 .24 .35 rg 135.3 84 m 135.3 85.27 134.27 86.3 133 86.3 c 131.73 86.3 130.7 85.27 130.7 84 c 130.7 82.73 131.73 81.7 133 81.7 c 134.27 81.7 135.3 82.73 135.3 84 c f
.09 .24 .35 rg 159.3 34 m 159.3 35.27 158.27 36.3 157 36.3 c 155.73 36.3 154.7 35.27 154.7 34 c 154.7 32.73 155.73 31.7 157 31.7 c 158.27 31.7 159.3 32.73 159.3 34 c f
.09 .24 .35 rg 159.3 74 m 159.3 75.27 158.27 76.3 157 76.3 c 155.73 76.3 154.7 75.27 154.7 74 c 154.7 72.73 155.73 71.7 157 71.7 c 158.27 71.7 159.3 72.73 159.3 74 c f
.09 .24 .35 rg 178.3 48 m 178.3 49.27 177.27 50.3 176 50.3 c 174.73 50.3 173.7 49.27 173.7 48 c 173.7 46.73 174.73 45.7 176 45.7 c 177.27 45.7 178.3 46.73 178.3 48 c f
.80 .85 .86 rg 177.94 88 m 177.94 89.071 177.071 89.94 176 89.94 c 174.929 89.94 174.06 89.071 174.06 88 c 174.06 86.929 174.929 86.06 176 86.06 c 177.071 86.06 177.94 86.929 177.94 88 c f
1 1 1 rg 177.18 88 m 177.18 88.652 176.652 89.18 176 89.18 c 175.348 89.18 174.82 88.652 174.82 88 c 174.82 87.348 175.348 86.82 176 86.82 c 176.652 86.82 177.18 87.348 177.18 88 c f
.80 .85 .86 RG 0.65 w [1.5 1.5] 0 d 210 30 m 210 70 l S 
.80 .85 .86 RG 0.65 w [1.5 1.5] 0 d 210 30 m 229 44 l S 
.80 .85 .86 RG 0.65 w [1.5 1.5] 0 d 210 30 m 253 34 l S 
.80 .85 .86 RG 0.65 w [1.5 1.5] 0 d 210 70 m 229 84 l S 
.80 .85 .86 RG 0.65 w [1.5 1.5] 0 d 210 70 m 253 74 l S 
.80 .85 .86 RG 0.65 w [1.5 1.5] 0 d 229 44 m 229 84 l S 
.80 .85 .86 RG 0.65 w [1.5 1.5] 0 d 229 44 m 272 48 l S 
.80 .85 .86 RG 0.65 w [1.5 1.5] 0 d 229 84 m 272 88 l S 
.80 .85 .86 RG 0.65 w [1.5 1.5] 0 d 253 34 m 253 74 l S 
.80 .85 .86 RG 0.65 w [1.5 1.5] 0 d 253 34 m 272 48 l S 
.80 .85 .86 RG 0.65 w [1.5 1.5] 0 d 253 74 m 272 88 l S 
.80 .85 .86 RG 0.65 w [1.5 1.5] 0 d 272 48 m 272 88 l S 
.035 .395 .42 RG 1 w [] 0 d 210 30 m 210 70 l S 
.035 .395 .42 RG 1 w [] 0 d 210 30 m 229 44 l S 
.035 .395 .42 RG 1 w [] 0 d 210 30 m 253 34 l S 
.035 .395 .42 RG 1 w [] 0 d 210 70 m 229 84 l S 
.035 .395 .42 RG 1 w [] 0 d 210 70 m 253 74 l S 
.035 .395 .42 RG 1 w [] 0 d 229 44 m 229 84 l S 
.035 .395 .42 RG 1 w [] 0 d 229 44 m 272 48 l S 
.035 .395 .42 RG 1 w [] 0 d 253 34 m 253 74 l S 
.035 .395 .42 RG 1 w [] 0 d 253 34 m 272 48 l S 
.035 .395 .42 RG 0.75 w  229 84 m 253 74 l 272 48 l 229 84 l S 
.09 .24 .35 rg 212.3 30 m 212.3 31.27 211.27 32.3 210 32.3 c 208.73 32.3 207.7 31.27 207.7 30 c 207.7 28.73 208.73 27.7 210 27.7 c 211.27 27.7 212.3 28.73 212.3 30 c f
.09 .24 .35 rg 212.3 70 m 212.3 71.27 211.27 72.3 210 72.3 c 208.73 72.3 207.7 71.27 207.7 70 c 207.7 68.73 208.73 67.7 210 67.7 c 211.27 67.7 212.3 68.73 212.3 70 c f
.09 .24 .35 rg 231.3 44 m 231.3 45.27 230.27 46.3 229 46.3 c 227.73 46.3 226.7 45.27 226.7 44 c 226.7 42.73 227.73 41.7 229 41.7 c 230.27 41.7 231.3 42.73 231.3 44 c f
.09 .24 .35 rg 231.3 84 m 231.3 85.27 230.27 86.3 229 86.3 c 227.73 86.3 226.7 85.27 226.7 84 c 226.7 82.73 227.73 81.7 229 81.7 c 230.27 81.7 231.3 82.73 231.3 84 c f
.09 .24 .35 rg 255.3 34 m 255.3 35.27 254.27 36.3 253 36.3 c 251.73 36.3 250.7 35.27 250.7 34 c 250.7 32.73 251.73 31.7 253 31.7 c 254.27 31.7 255.3 32.73 255.3 34 c f
.09 .24 .35 rg 255.3 74 m 255.3 75.27 254.27 76.3 253 76.3 c 251.73 76.3 250.7 75.27 250.7 74 c 250.7 72.73 251.73 71.7 253 71.7 c 254.27 71.7 255.3 72.73 255.3 74 c f
.09 .24 .35 rg 274.3 48 m 274.3 49.27 273.27 50.3 272 50.3 c 270.73 50.3 269.7 49.27 269.7 48 c 269.7 46.73 270.73 45.7 272 45.7 c 273.27 45.7 274.3 46.73 274.3 48 c f
.80 .85 .86 rg 273.94 88 m 273.94 89.071 273.071 89.94 272 89.94 c 270.929 89.94 270.06 89.071 270.06 88 c 270.06 86.929 270.929 86.06 272 86.06 c 273.071 86.06 273.94 86.929 273.94 88 c f
1 1 1 rg 273.18 88 m 273.18 88.652 272.652 89.18 272 89.18 c 271.348 89.18 270.82 88.652 270.82 88 c 270.82 87.348 271.348 86.82 272 86.82 c 272.652 86.82 273.18 87.348 273.18 88 c f
.80 .85 .86 RG 0.65 w [1.5 1.5] 0 d 306 30 m 306 70 l S 
.80 .85 .86 RG 0.65 w [1.5 1.5] 0 d 306 30 m 325 44 l S 
.80 .85 .86 RG 0.65 w [1.5 1.5] 0 d 306 30 m 349 34 l S 
.80 .85 .86 RG 0.65 w [1.5 1.5] 0 d 306 70 m 325 84 l S 
.80 .85 .86 RG 0.65 w [1.5 1.5] 0 d 306 70 m 349 74 l S 
.80 .85 .86 RG 0.65 w [1.5 1.5] 0 d 325 44 m 325 84 l S 
.80 .85 .86 RG 0.65 w [1.5 1.5] 0 d 325 44 m 368 48 l S 
.80 .85 .86 RG 0.65 w [1.5 1.5] 0 d 325 84 m 368 88 l S 
.80 .85 .86 RG 0.65 w [1.5 1.5] 0 d 349 34 m 349 74 l S 
.80 .85 .86 RG 0.65 w [1.5 1.5] 0 d 349 34 m 368 48 l S 
.80 .85 .86 RG 0.65 w [1.5 1.5] 0 d 349 74 m 368 88 l S 
.80 .85 .86 RG 0.65 w [1.5 1.5] 0 d 368 48 m 368 88 l S 
.035 .395 .42 RG 1 w [] 0 d 306 30 m 306 70 l S 
.035 .395 .42 RG 1 w [] 0 d 306 30 m 325 44 l S 
.035 .395 .42 RG 1 w [] 0 d 306 30 m 349 34 l S 
.035 .395 .42 RG 1 w [] 0 d 306 70 m 349 74 l S 
.035 .395 .42 RG 1 w [] 0 d 325 44 m 368 48 l S 
.035 .395 .42 RG 1 w [] 0 d 349 34 m 349 74 l S 
.035 .395 .42 RG 1 w [] 0 d 349 34 m 368 48 l S 
.035 .395 .42 RG 0.75 w  325 84 m 349 74 l 368 48 l 325 84 l S 
.74 .29 .13 RG 1.5 w  282 80 m 325 84 l S 
.74 .29 .13 RG 0.95 w  306 70 m 282 80 l 325 44 l S
.74 .29 .13 RG 0.95 w  282 80 m 306 30 l S 
.74 .29 .13 rg 284.65 80 m 284.65 81.464 283.464 82.65 282 82.65 c 280.536 82.65 279.35 81.464 279.35 80 c 279.35 78.536 280.536 77.35 282 77.35 c 283.464 77.35 284.65 78.536 284.65 80 c f
.09 .24 .35 rg 308.3 30 m 308.3 31.27 307.27 32.3 306 32.3 c 304.73 32.3 303.7 31.27 303.7 30 c 303.7 28.73 304.73 27.7 306 27.7 c 307.27 27.7 308.3 28.73 308.3 30 c f
.09 .24 .35 rg 308.3 70 m 308.3 71.27 307.27 72.3 306 72.3 c 304.73 72.3 303.7 71.27 303.7 70 c 303.7 68.73 304.73 67.7 306 67.7 c 307.27 67.7 308.3 68.73 308.3 70 c f
.09 .24 .35 rg 327.3 44 m 327.3 45.27 326.27 46.3 325 46.3 c 323.73 46.3 322.7 45.27 322.7 44 c 322.7 42.73 323.73 41.7 325 41.7 c 326.27 41.7 327.3 42.73 327.3 44 c f
.09 .24 .35 rg 327.3 84 m 327.3 85.27 326.27 86.3 325 86.3 c 323.73 86.3 322.7 85.27 322.7 84 c 322.7 82.73 323.73 81.7 325 81.7 c 326.27 81.7 327.3 82.73 327.3 84 c f
.09 .24 .35 rg 351.3 34 m 351.3 35.27 350.27 36.3 349 36.3 c 347.73 36.3 346.7 35.27 346.7 34 c 346.7 32.73 347.73 31.7 349 31.7 c 350.27 31.7 351.3 32.73 351.3 34 c f
.09 .24 .35 rg 351.3 74 m 351.3 75.27 350.27 76.3 349 76.3 c 347.73 76.3 346.7 75.27 346.7 74 c 346.7 72.73 347.73 71.7 349 71.7 c 350.27 71.7 351.3 72.73 351.3 74 c f
.09 .24 .35 rg 370.3 48 m 370.3 49.27 369.27 50.3 368 50.3 c 366.73 50.3 365.7 49.27 365.7 48 c 365.7 46.73 366.73 45.7 368 45.7 c 369.27 45.7 370.3 46.73 370.3 48 c f
.80 .85 .86 rg 369.94 88 m 369.94 89.071 369.071 89.94 368 89.94 c 366.929 89.94 366.06 89.071 366.06 88 c 366.06 86.929 366.929 86.06 368 86.06 c 369.071 86.06 369.94 86.929 369.94 88 c f
1 1 1 rg 369.18 88 m 369.18 88.652 368.652 89.18 368 89.18 c 367.348 89.18 366.82 88.652 366.82 88 c 366.82 87.348 367.348 86.82 368 86.82 c 368.652 86.82 369.18 87.348 369.18 88 c f
}}
\lab{48}{11}{$P_{\rm pr}$}
\lab{145}{11}{$P_{\rm oct}$}
\lab{241}{11}{$P_7$}
\lab{331}{11}{$P_8$}
\end{picture}
\caption{Convex hulls of the four contact sets. The solid dots are the marks, and the dotted lines indicate the unit cube. In the last picture the new point lies one step beyond the adjacent corner.}\label{fig:four}
\end{figure}

For $P_8$ all eight parities are represented. In this case the condition that no further lattice point enter the body gives no additional restriction on the planes once the contacts are strict. For $P_7$ just four further lattice points need be considered. This scarcity of restrictions makes direct subdivision expensive. In Section~\ref{s:finish} we use affine symmetries to transfer width estimates between regions of possible planes.

Section~\ref{s:lower} describes the extremal example. Section~\ref{s:reduce} gives the geometric reductions, and Sections~\ref{s:deform}--\ref{s:translate} prove Theorem~\ref{tet}. Section~\ref{s:catalog} gives the list for Theorem~\ref{finite}. Section~\ref{s:cube} treats the ordinary cube directly, Sections~\ref{s:geometry} and~\ref{s:account} treat 47 sets, and Sections~\ref{s:last} and~\ref{s:finish} treat the four sets of Figure~\ref{fig:four}.

\section{A tetrahedron attaining the bound}\label{s:lower}

We recall the construction of Codenotti and Santos in the coordinates of \cite{ACMS}. Two features recur later. The body is the convex hull of two skew segments, and the lattice induced on parallel layers depends on the parity of the layer.

Set $s=\sqrt2$, $u=(W,s)$ and $v=(-s,W)$. Take the segment with endpoints $\pm u$ in the plane $z=W$ and the segment with endpoints $\pm v$ in the plane $z=-W$. Denote their convex hull by $T$. The affine lattice in these coordinates is
\[
 \Lambda=\{(x,y,z)\in(2\Z+1)^3:x+y+z\equiv1\pmod4\}.
\]
When the lattice is affine, the directions in the definition of width are the nonzero linear forms taking integral values on its difference lattice. An affine isomorphism carrying the lattice onto $\Z^3$ preserves both hollowness and width.

\begin{prop}[Codenotti--Santos]\label{lower}
The tetrahedron $T$ is hollow with respect to $\Lambda$ and has lattice width $W$.
\end{prop}
\begin{proof}
Its horizontal section at height $z$ is the rectangle
\[
  \left\{\alpha u+\beta v:\ |\alpha|\le\frac{W+z}{2W},\
                            |\beta|\le\frac{W-z}{2W}\right\}.
\]
The transformation $(x,y,z)\mapsto(-y,x,-z)$ preserves $T$ and $\Lambda$. It therefore suffices to examine the layers at heights 1 and 3, shown in Figure~\ref{fig:e2}.

\begin{figure}[ht]
\centering\makebox[\linewidth][c]{%
\begin{picture}(390,143)
\put(0,0){\ink{1 J 1 j [] 0 d
.80 .85 .86 RG 0.5 w  33.1 26 m 158.9 26 l S 
.80 .85 .86 RG 0.5 w  45 18.35 m 45 135.65 l S 
.80 .85 .86 RG 0.5 w  33.1 60 m 158.9 60 l S 
.80 .85 .86 RG 0.5 w  79 18.35 m 79 135.65 l S 
.80 .85 .86 RG 0.5 w  33.1 94 m 158.9 94 l S 
.80 .85 .86 RG 0.5 w  113 18.35 m 113 135.65 l S 
.80 .85 .86 RG 0.5 w  33.1 128 m 158.9 128 l S 
.80 .85 .86 RG 0.5 w  147 18.35 m 147 135.65 l S 
.035 .395 .42 RG 1.15 w .87 .95 .945 rg  125.021 113.062 m 142.021 72.021 l 66.979 40.938 l 49.979 81.979 l h B 
.09 .24 .35 rg 46.9 60 m 46.9 61.049 46.049 61.9 45 61.9 c 43.951 61.9 43.1 61.049 43.1 60 c 43.1 58.951 43.951 58.1 45 58.1 c 46.049 58.1 46.9 58.951 46.9 60 c f
.09 .24 .35 rg 46.9 128 m 46.9 129.049 46.049 129.9 45 129.9 c 43.951 129.9 43.1 129.049 43.1 128 c 43.1 126.951 43.951 126.1 45 126.1 c 46.049 126.1 46.9 126.951 46.9 128 c f
.09 .24 .35 rg 80.9 26 m 80.9 27.049 80.049 27.9 79 27.9 c 77.951 27.9 77.1 27.049 77.1 26 c 77.1 24.951 77.951 24.1 79 24.1 c 80.049 24.1 80.9 24.951 80.9 26 c f
.74 .29 .13 rg 81.65 94 m 81.65 95.464 80.464 96.65 79 96.65 c 77.536 96.65 76.35 95.464 76.35 94 c 76.35 92.536 77.536 91.35 79 91.35 c 80.464 91.35 81.65 92.536 81.65 94 c f
.74 .29 .13 rg 115.65 60 m 115.65 61.464 114.464 62.65 113 62.65 c 111.536 62.65 110.35 61.464 110.35 60 c 110.35 58.536 111.536 57.35 113 57.35 c 114.464 57.35 115.65 58.536 115.65 60 c f
.09 .24 .35 rg 114.9 128 m 114.9 129.049 114.049 129.9 113 129.9 c 111.951 129.9 111.1 129.049 111.1 128 c 111.1 126.951 111.951 126.1 113 126.1 c 114.049 126.1 114.9 126.951 114.9 128 c f
.09 .24 .35 rg 148.9 26 m 148.9 27.049 148.049 27.9 147 27.9 c 145.951 27.9 145.1 27.049 145.1 26 c 145.1 24.951 145.951 24.1 147 24.1 c 148.049 24.1 148.9 24.951 148.9 26 c f
.09 .24 .35 rg 148.9 94 m 148.9 95.049 148.049 95.9 147 95.9 c 145.951 95.9 145.1 95.049 145.1 94 c 145.1 92.951 145.951 92.1 147 92.1 c 148.049 92.1 148.9 92.951 148.9 94 c f
.80 .85 .86 RG 0.5 w  229.1 26 m 354.9 26 l S 
.80 .85 .86 RG 0.5 w  241 18.35 m 241 135.65 l S 
.80 .85 .86 RG 0.5 w  229.1 60 m 354.9 60 l S 
.80 .85 .86 RG 0.5 w  275 18.35 m 275 135.65 l S 
.80 .85 .86 RG 0.5 w  229.1 94 m 354.9 94 l S 
.80 .85 .86 RG 0.5 w  309 18.35 m 309 135.65 l S 
.80 .85 .86 RG 0.5 w  229.1 128 m 354.9 128 l S 
.80 .85 .86 RG 0.5 w  343 18.35 m 343 135.65 l S 
.035 .395 .42 RG 1.15 w .87 .95 .945 rg  345.062 103.104 m 347.979 96.062 l 238.938 50.896 l 236.021 57.938 l h B 
.09 .24 .35 rg 242.9 26 m 242.9 27.049 242.049 27.9 241 27.9 c 239.951 27.9 239.1 27.049 239.1 26 c 239.1 24.951 239.951 24.1 241 24.1 c 242.049 24.1 242.9 24.951 242.9 26 c f
.09 .24 .35 rg 242.9 94 m 242.9 95.049 242.049 95.9 241 95.9 c 239.951 95.9 239.1 95.049 239.1 94 c 239.1 92.951 239.951 92.1 241 92.1 c 242.049 92.1 242.9 92.951 242.9 94 c f
.09 .24 .35 rg 276.9 60 m 276.9 61.049 276.049 61.9 275 61.9 c 273.951 61.9 273.1 61.049 273.1 60 c 273.1 58.951 273.951 58.1 275 58.1 c 276.049 58.1 276.9 58.951 276.9 60 c f
.09 .24 .35 rg 276.9 128 m 276.9 129.049 276.049 129.9 275 129.9 c 273.951 129.9 273.1 129.049 273.1 128 c 273.1 126.951 273.951 126.1 275 126.1 c 276.049 126.1 276.9 126.951 276.9 128 c f
.09 .24 .35 rg 310.9 26 m 310.9 27.049 310.049 27.9 309 27.9 c 307.951 27.9 307.1 27.049 307.1 26 c 307.1 24.951 307.951 24.1 309 24.1 c 310.049 24.1 310.9 24.951 310.9 26 c f
.09 .24 .35 rg 310.9 94 m 310.9 95.049 310.049 95.9 309 95.9 c 307.951 95.9 307.1 95.049 307.1 94 c 307.1 92.951 307.951 92.1 309 92.1 c 310.049 92.1 310.9 92.951 310.9 94 c f
.09 .24 .35 rg 344.9 60 m 344.9 61.049 344.049 61.9 343 61.9 c 341.951 61.9 341.1 61.049 341.1 60 c 341.1 58.951 341.951 58.1 343 58.1 c 344.049 58.1 344.9 58.951 344.9 60 c f
.09 .24 .35 rg 344.9 128 m 344.9 129.049 344.049 129.9 343 129.9 c 341.951 129.9 341.1 129.049 341.1 128 c 341.1 126.951 341.951 126.1 343 126.1 c 344.049 126.1 344.9 126.951 344.9 128 c f
}}
\lab{49}{107}{$(-1,1)$}\lab{143}{47}{$(1,-1)$}
\lab{96}{7}{$z=1$}\lab{292}{7}{$z=3$}
\end{picture}}
\caption{Horizontal sections of the extremal tetrahedron in the affine lattice. Exactly two points touch the section on the left. Neither of the two parallel long sides on the right reaches a lattice point.}\label{fig:e2}
\end{figure}
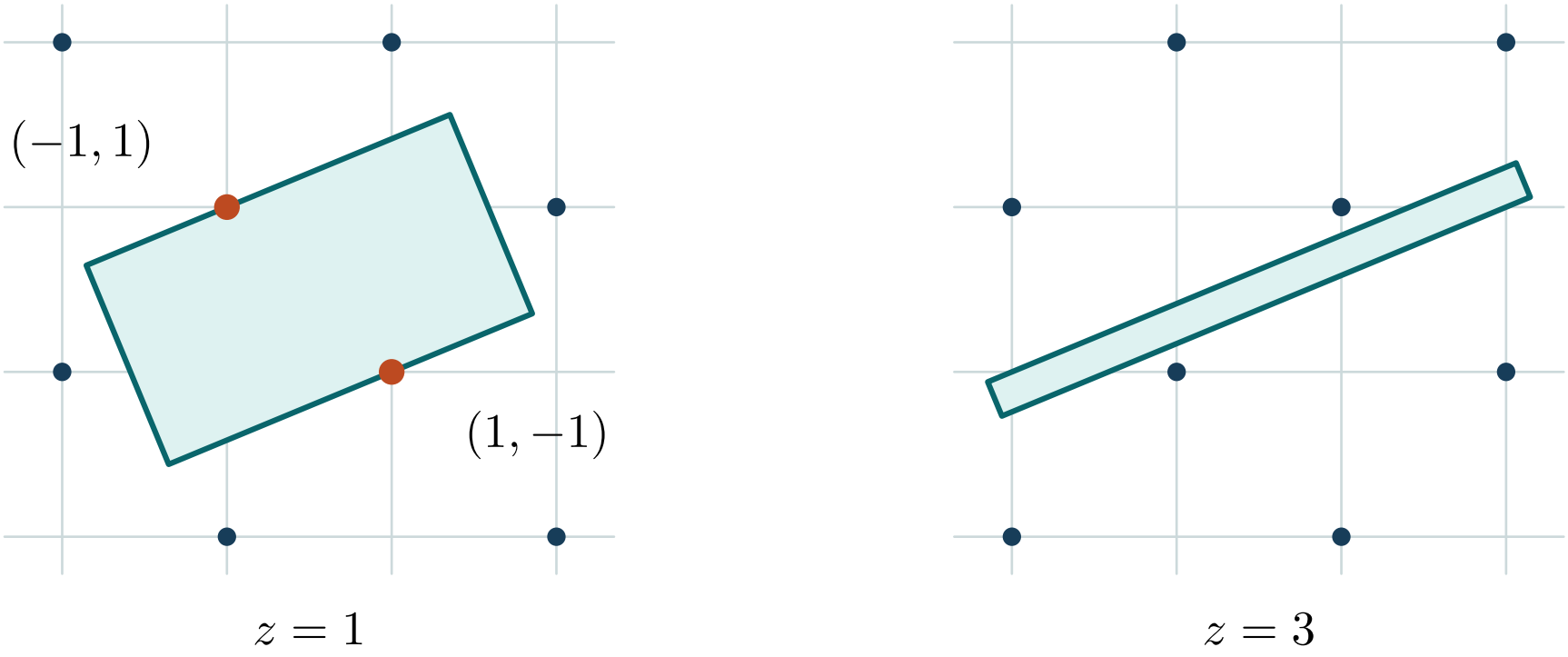

Orthogonality and $\|u\|^2=\|v\|^2=4W$ give
\[
 x^2+y^2\le2W+\frac{2z^2}{W},\qquad |-sx+Wy|\le2(W-z).
\]
At height 1 the first bound is less than 10. The only possible pairs of odd integers are $(1,-1)$ and $(-1,1)$ by the congruence. Both give equality in the second bound since $W+s=2(W-1)$. At height 3 each coordinate is in $\{\pm1,\pm3\}$ and $x\equiv y\bmod 4$. If the two coordinates have the same sign they are equal. Otherwise the two terms in $-sx+Wy$ have the same sign. In both cases its absolute value is at least $2>2(W-3)$.

The difference lattice is generated by $(2,2,0),(2,0,2),(0,2,2)$. Hence the dual lattice consists of triples $(l,m,n)/4$ with $l,m,n$ of the same parity. Put $A=|Wl+sm|$ and $C=|-sl+Wm|$. Projecting the two segments gives the lower bound
\[
                      (2W|n|+A+C)/4
\]
for the width in this direction. Since $A^2+C^2=4W(l^2+m^2)$, if $|n|=1$ then $A+C=2W$ for $|l|=|m|=1$ and $A+C\ge\sqrt{40W}$ otherwise. If $n=0$, the width is exactly $\max(A,C)/2$. It equals $W$ for $l^2+m^2=4$ and is at least $2\sqrt W>W$ for $l^2+m^2\ge8$. Finally $|n|\ge2$ gives width at least $W$, with equality in the vertical direction $(0,0,1)/2$.
\end{proof}
\section{Passing to a polytope with isolated contacts}\label{s:reduce}

We need two consequences of the strict inequality on width. One bounds the size of an inscribed lattice simplex. The other lets us change the combinatorics of the boundary.

\subsection{A restriction on chords}
For a primitive lattice vector $a$, the length of a chord parallel to $a$ is measured in units of $\|a\|$.

\begin{lem}\label{chord}
If $K$ is hollow and $w(K)>B$, then
\[
  (K-K)\cap L(\Z^3\setminus\{0\})=\varnothing,
                 \qquad 6\vol(K)<120 .
\]
\end{lem}
\begin{proof}
We give a direct proof of the chord inequality implicit in \cite[Lemma 5.1, (14)]{ACMS}. Suppose there is a chord of length $l>1$ in a primitive direction $a$. Let $\pi$ be the quotient along $a$ and let $y$ be the projection of the chord. The image $\pi\Z^3$ is a planar lattice, since $a$ extends to an integral basis. For $0<t<1-1/l$ the planar body
\[
                            (1-t)y+t\pi K
\]
is hollow. Indeed, if it contained a lattice point in its interior, write the point as $(1-t)y+t\pi x$ with $x\in\ints K$, using $\pi(\ints K)=\ints(\pi K)$. Combining the original chord with $x$ in these proportions gives an open chord of length $(1-t)l>1$ inside $K$ on a line through a lattice point. This is impossible.

Integer forms on the quotient pull back to integer forms, so $w(\pi K)\ge w(K)$. Hurkens' planar theorem \cite{Hur} and passage to the limit give
\[
                  (1-1/l)w(K)\le 1+2/\sqrt3 .
\]
But $\frac{19}{12}(1+2/\sqrt3)<B$. Thus $l<L$. A chord in a nonprimitive direction would only be longer in primitive units. The first assertion follows by taking a subchord of length $L$ if necessary. In particular the integer translates of $L^{-1}K$ are disjoint. Integrating their indicators over a fundamental cube gives $\vol(K)\le L^3$, and $6\cdot19^3<120\cdot7^3$.
\end{proof}

\subsection{Maximality and parity}
For the moment there may be several choices of a mark on a given facet.

\begin{lem}\label{maximal}
A hollow body of width greater than $B$ is contained in a bounded hollow polytope with a mark on every facet. Any such polytope has between four and eight facets.
\end{lem}
\begin{proof}
Enlarge the body to an inclusion-maximal closed convex set with lattice-free interior. Indeed, the closure of the union of a chain of closed convex supersets with lattice-free interiors is an upper bound for the chain. If a lattice point were interior to this closure, four points in the union could be chosen to enclose it strictly in their tetrahedron. Some member of the chain contains all four, a contradiction. Zorn's lemma now applies.

By the structure theorem of Lovász \cite{Lo}, in the form proved in \cite[Theorem 1]{Av}, the maximal set is a polyhedron with a mark on each facet, and its recession cone is a rational linear subspace. If the recession space $V$ is nonzero, the maximal set is a union of cosets of $V$. Its image modulo $V$ is a bounded polytope, since projection of a polyhedron projects its recession cone. This image is hollow for the quotient lattice. Indeed the inverse image of a lattice point in the interior would contain an interior lattice point of the original set. The dimension cannot be zero, since then the maximal set would be all of space. In dimension one the width is at most 1, and in dimension two it is at most $1+2/\sqrt3$. Pulling back a minimizing form contradicts the original width. Thus the polyhedron is bounded.

Choose one mark on each facet. The open segment between any two marks is interior to the polytope, since for each facet at least one of the two endpoints lies strictly on its inner side. Two marks congruent modulo 2 would give an interior lattice midpoint. There are only eight parity classes.
\end{proof}

In fact, every convex combination involving at least two distinct marks with positive coefficients is interior. In particular, every subset of the selected marks is in convex position, and its convex hull contains no other lattice points. Five marks must affinely span space. A rational affine plane containing lattice points has a rank-two lattice of differences, hence at most four parity classes of its own.

\subsection{Splitting a facet}
An extra lattice point on the boundary allows us to gain a facet. The difficulty is to keep the interior hollow while making room for the new facet.

\begin{lem}\label{split}
Let $K$ be a bounded hollow polytope of width greater than $\lambda$ with one selected mark on each facet. If $K$ contains any further lattice point, there exists a bounded hollow polytope of width greater than $\lambda$ with one more facet and a mark on every facet.
\end{lem}
\begin{proof}
First suppose an additional point lies in the relative interior of a facet with selected mark $p$. On the segment to that point let $q$ be the first lattice point after $p$. Then $q-p$ is primitive, so there is an integer affine function $\ell$ with $\ell(p)=0$ and $\ell(q)=1$. Replace the inequality $f\le0$ of the facet by the pair
\begin{equation}\label{eq:roof}
                 f\le t\ell,\qquad f\le t(1-\ell),\qquad t>0 .
\end{equation}
At an integer point at least one right-hand side of \eqref{eq:roof} is nonpositive. The region added beyond the old plane lies strictly between the levels $\ell=0$ and $\ell=1$ (Figure~\ref{fig:e3}). Hence no new interior lattice point can be created. The two new facets contain $p$ and $q$, respectively, in their relative interiors. All other marks are preserved for small $t$.

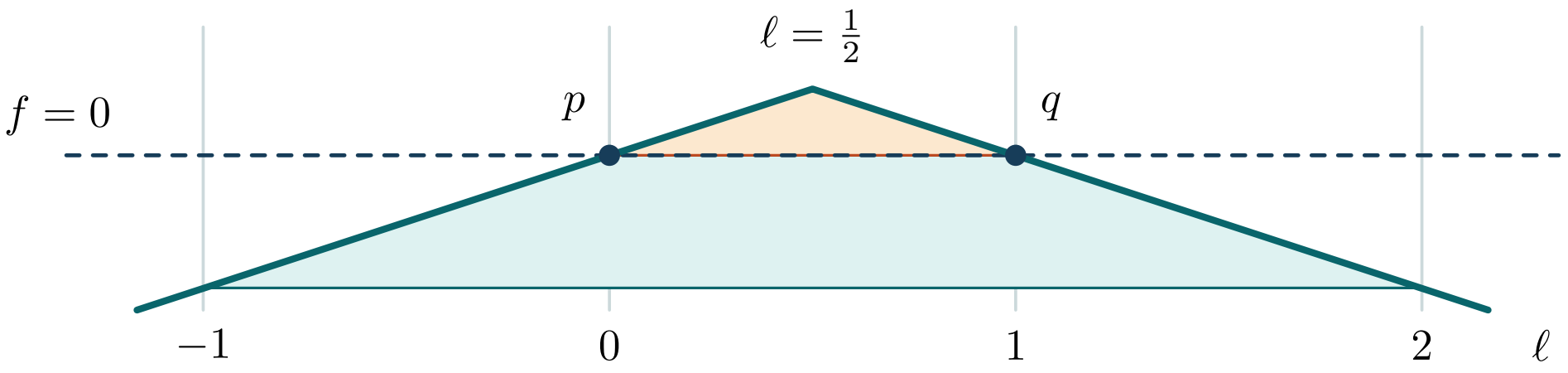
\begin{figure}[ht]
\centering\makebox[\linewidth][c]{%
\begin{picture}(382,90)
\put(0,0){\ink{1 J 1 j [] 0 d
.80 .85 .86 RG 0.7 w  53 15 m 53 79 l S 
.80 .85 .86 RG 0.7 w  145 15 m 145 79 l S 
.80 .85 .86 RG 0.7 w  237 15 m 237 79 l S 
.80 .85 .86 RG 0.7 w  329 15 m 329 79 l S 
.035 .395 .42 RG 0.6 w .87 .95 .945 rg  53 20 m 145 50 l 237 50 l 329 20 l h B 
.74 .29 .13 RG 0.6 w .99 .91 .81 rg  145 50 m 191 65 l 237 50 l h B 
.09 .24 .35 RG 0.9 w [3 3] 0 d 22 50 m 360 50 l S 
.035 .395 .42 RG 1.55 w [] 0 d 38 15 m 191 65 l 344 15 l S 
.09 .24 .35 rg 147.4 50 m 147.4 51.325 146.325 52.4 145 52.4 c 143.675 52.4 142.6 51.325 142.6 50 c 142.6 48.675 143.675 47.6 145 47.6 c 146.325 47.6 147.4 48.675 147.4 50 c f
.09 .24 .35 rg 239.4 50 m 239.4 51.325 238.325 52.4 237 52.4 c 235.675 52.4 234.6 51.325 234.6 50 c 234.6 48.675 235.675 47.6 237 47.6 c 238.325 47.6 239.4 48.675 239.4 50 c f
}}
\lab{53}{7}{$-1$}\lab{145}{7}{$0$}\lab{237}{7}{$1$}\lab{329}{7}{$2$}
\lab{137}{61}{$p$}\lab{245}{61}{$q$}\lab{191}{77}{$\ell=\tfrac12$}
\lab{20}{59}{$f=0$}\lab{356}{7}{$\ell$}
\end{picture}}
\caption{Replacing one plane by two. In the coordinates $(\ell,f)$ the new boundary rises above the old one only between consecutive lattice levels.}\label{fig:e3}
\end{figure}

Two elementary observations will justify the perturbations used here and below. First, a slightly contracted copy of the original body about an interior point still has width greater than $\lambda$. It satisfies all facet inequalities strictly, hence remains inside after a sufficiently small change. Second, for a bounded intersection with outward normals $n_i$,
\[
                          \min_{\|v\|=1}\max_i n_i\cdot v>0 .
\]
This remains true with a uniform positive lower bound under small changes. The nearby intersections therefore lie in a common ball. Only finitely many exterior lattice points need to be kept outside.

Suppose instead that each additional lattice point belongs to at least two facets. Choose such a point $q$. Turn a plane containing $q$ about its selected mark so that $q$ moves to the strict inner side. All other additional lattice points are still kept from the interior by at least one unchanged plane. The selected marks retain all their strict inequalities, and the preceding observations apply. Repeat until an additional point is on just one facet. Throughout this process we can keep turning planes through the same $q$, taking the changes small enough that the strict inequalities already attained at $q$ persist. Each turn decreases the number of facets through $q$. The first part of the proof now applies.
\end{proof}

Consequently, among hollow polytopes of width greater than a prescribed $\lambda\ge B$ with a mark on each facet, one with the most facets has no further lattice points. This observation has two uses. It makes the incidence equations stable under small perturbations, and it allows us to exclude a candidate as soon as we can force one more lattice point into it.

\section{A deformation that fixes the contacts}\label{s:deform}

To prove Theorem~\ref{tet}, suppose throughout Sections~\ref{s:deform}--\ref{s:translate} that its conclusion fails. There is a hollow tetrahedron of width $w_*>\lambda\ge W$ with a mark on each facet. Fix these four marks, with their facet assignments. We will first construct an extremum at which the contact equations can be used in both directions.

\subsection{Compactness up to shear}\label{s:compact}
Consider hollow tetrahedra of width at least $w_*$ in which each fixed mark belongs to its assigned \emph{closed} facet. We label the vertices by their opposite facets. If the marks are affinely independent, replace any one mark by an arbitrary vertex. The resulting tetrahedron lies in the body and has volume less than 20 by Lemma~\ref{chord}. Cramer's rule bounds all four barycentric coordinates of that vertex in the fixed simplex of marks. The limit of any convergent sequence of vertex tuples is full dimensional since its convex hull contains the fixed simplex of marks.

If the marks lie in a plane, they form an empty lattice quadrilateral. Each triangle cut off by a diagonal is unimodular in the plane lattice. Indeed, if two edge vectors had index larger than one there would be an extra lattice point in their half-open parallelogram. That point or its reflection in the centre would give an extra point in the triangle. Taking the diagonal to $[0,e_1]$ and one of the two other vertices to $(0,1)$, the last vertex is $(k,-1)$. Interior intersection of the diagonals forces $0<k<2$. Thus $k=1$ and, after an integral change of basis, the marks are the corners of the unit square in $z=0$. A basis of this plane lattice extends to a basis of the full lattice.

Write $v=(v_H,z(v))$ with $v_H\in\R^2$. Applied to the triangle $0,e_1,e_2$ and each vertex, the volume bound gives $|z(v)|<120$. At least one vertex $v$ has $|z(v)|\ge w_*/2$. Apply a shear
\[
                   (x,z)\longmapsto (x+bz,z),\qquad b\in\Z^2,
\]
fixing the entire marked plane, so that $\|v_H\|_\infty\le |z(v)|/2$. The determinants on $0,e_i,v,u$ for $i=1,2$ give, for each other vertex $u$,
\[
                         \|z(v)u_H-z(u)v_H\|_\infty<120 .
\]
This bounds $u_H$ uniformly. A subsequential limit contains the fixed base triangle and a point at height of absolute value at least $w_*/2$.

In either case the vertices of a maximizing sequence can now be taken in a fixed compact set. In a full-dimensional limit the facet assignments persist, and every interior point eventually belongs to the interiors of the approximants. The limit is hollow. Near it the tetrahedra have a common inner ball. To see continuity, bound the width in one fixed coordinate direction by $M$ in this neighbourhood. If the common ball has radius $r$, only the finitely many directions of norm at most $M/(2r)$ can attain the minimum. Each of their widths varies continuously with the vertices. This also shows that the supremum over the fixed incidence conditions is finite and attained.

\subsection{Choosing the extremum}
First maximize width, then volume among the width maximizers. One more choice is needed. Write $\cE$ for the six edge vectors, with arbitrary orientations. In the affinely independent case maximize $J=\sum_{e\in\cE}\|e\|^2$ among the remaining tetrahedra. In the coplanar case maximize
\begin{equation}\label{eq:J}
 J=\sum_{e\in\cE}z(e)^2+
       \sum_{\{e,f\}\subset\cE}\|z(e)f_H-z(f)e_H\|^2 .
\end{equation}
The last summands are sums of squared projected areas in the two vertical coordinate planes. The shear used for compactness preserves them. Consequently all three successive maxima are attained.

Suppose a facet of the resulting tetrahedron contains no relative interior lattice point. Move just this facet out parallel to itself until it first acquires such a point. The other three open half-spaces intersect in a full-dimensional open cone, which contains lattice points. Every bounded amount of motion leaves the tetrahedron bounded, so there is a first encounter. Lattice points on edges of the moving facet remain on a fixed facet. The motion preserves hollowness and cannot decrease width. After at most four such moves every facet has a mark.

If any move was made, the original four points remain on the boundary. At each displacement every lattice point of the moving facet belongs also to a facet held fixed during that step. Thus a lattice point already on the boundary remains there after each displacement. The first newly acquired mark was outside the preceding tetrahedron. There are therefore at least five lattice points at the end. If no move was made but a fixed mark was on an edge, we also have an additional point besides the four relative interior marks. Either outcome contradicts Lemma~\ref{split} and our assumption. Any further lattice point would likewise allow us to split a facet. Thus the maximizing tetrahedron $K$ has exactly the four prescribed contacts, all strict with respect to the other facets.

\subsection{A rank-one variation}
Put $w=w(K)$. We identify opposite primitive integer directions, and call $u$ a \emph{minimum direction} when $w_u(K)=w$. A \emph{support edge} for $u$ is the difference $v_u$ of a maximizing and a minimizing vertex, ordered so that $u^Tv_u=w$. There can be several such edges.

\begin{lem}\label{rank}
Suppose that two nonzero vectors $a,b$ have the following property. For each minimum direction one can choose a support edge such that
\begin{equation}\label{eq:ab}
                         (u^Ta)(b^Tv_u)=0 .
\end{equation}
Then the marks are coplanar. In the square coordinates of Section~\ref{s:compact}, $a$ is horizontal and $b^T$ is a multiple of $z$.
\end{lem}
\begin{proof}
Index vertices and opposite marks by $0,1,2,3$ and translate by a lattice vector so that $p_0=0$. Let $E$ have as columns the three edges issuing from vertex 0, and put $P=[p_1\ p_2\ p_3]$. With
\[
                       R=I+tab^T
\]
replace $E$ by $sRE$ and put vertex 0 at $\tau$. Both the scalar $s$ and the translation are determined by the four incidence equations. For $i=1,2,3$ we must have
\[
                     ((RE)^{-1}\tau)_i=((RE)^{-1}p_i)_i.
\]
The face opposite vertex 0 contains the origin precisely when
$\bb^T(RE)^{-1}(-\tau)=s$. Hence
\begin{equation}\label{eq:scale}
                       s=-\tr(E^{-1}R^{-1}P),\qquad s(0)=1 .
\end{equation}
Here $(RE)^{-1}$ acts on the original points. We never invert the matrix $P$ of marks, so \eqref{eq:scale} also applies when the marks are coplanar.

For either sign of a sufficiently small $t$, strict contact and hollowness persist. For every old minimum direction the chosen pair of vertices has projected difference $sw$ by \eqref{eq:ab}. For small $t$ a common inner ball rules out all but finitely many directions of width at most $2w$. The remaining directions that did not attain $w$ at $t=0$ still have width greater than $sw$, by continuity. If $s>1$, the deformation would give an admissible tetrahedron of strictly greater width, contrary to the first maximization. Thus $s\le1$ locally. The inverse formula
\[
               R^{-1}=I-\frac{t}{1+tb^Ta}ab^T
\]
makes $s$ fractional linear in $t$. An interior maximum forces $s\equiv1$. The width therefore stays constant. Since $\det R=1+tb^Ta$, maximality of volume forces $b^Ta=0$.

For independent marks the coefficient of $t^2$ in $J$ is $\|a\|^2\sum_e(b^Te)^2>0$, which contradicts maximality at $t=0$. For coplanar marks every expression being squared in \eqref{eq:J} is affine in $t$. Indeed, in the area terms the two quadratic contributions cancel. Each linear coefficient must vanish. The height terms first give $z(a)=0$. The remaining equations are
\[
                      (z(e)b^Tf-z(f)b^Te)a_H=0
\]
for all edge pairs. Since the edges span space and $a_H\ne0$, we have $b^T\in\R z$.
\end{proof}

\begin{cor}\label{atleastfive}
The minimum directions span three-space. There are at least five of them.
\end{cor}
\begin{proof}
Otherwise, in the nonspanning case take $a$ perpendicular to all of them and $b$ arbitrary, contradicting Lemma~\ref{rank}. If there are at most four, split them into two groups of size at most two. Choose $a$ perpendicular to the directions in the first group, and $b$ perpendicular to the chosen support edges in the second. The lemma forces coplanarity and all the latter edges to be horizontal. Placing each direction in turn in the second group shows that we can choose horizontal support edges for every direction. We can now take both $a$ and $b$ vertical in \eqref{eq:ab}. This contradicts the assertion about $a$ in Lemma~\ref{rank}.
\end{proof}

One geometric feature of the exceptional shear will be useful. In the coplanar case every triangular facet crosses the plane of the square. It cannot lie in the plane since the other marks satisfy its inequality strictly. Its relative interior meets the plane, so it has vertices of both signs of height. Hence exactly two vertices are above the plane and two below. From each vertex there is at most one horizontal edge.
\section{The index of three minimum directions}\label{s:index}

Three independent directions of minimum width place a tetrahedron in a cube, but the lattice in the resulting coordinates may have index greater than one. We show that above the conjectured bound this obstruction disappears. In this section we need no extremality assumption.

\begin{prop}\label{basis}
Let $K$ be a hollow tetrahedron of width $w>W$. Any three independent minimum directions form a basis of the dual lattice.
\end{prop}

\subsection{Averaging the coefficients}
Write the three directions as the columns of an integer matrix $U$ and put $q=|\det U|$. In each class of $U^{-1}\Z^3/\Z^3$ take the representative $\xi$ in $[-1/2,1/2)^3$. Every nonzero representative has $\|\xi\|_1\ge1$, since otherwise $w_{U\xi}(K)\le w\|\xi\|_1<w$. In any fixed coordinate the residues modulo 1 are uniformly distributed on a finite subgroup of $\R/\Z$. On the subgroup of order $m$ the mean distance to the nearest integer is $\lfloor m^2/4\rfloor/m^2\le1/4$. Thus
\[
                   q-1\le\sum_{\xi}\|\xi\|_1\le3q/4 .
\]
In particular $q\le4$.

If $q=4$, both inequalities are equalities. An element of order two has exactly two nonzero coordinates, both half-integral. The associated integer direction has width $w$. Replacing one of the two participating columns by it gives a triple of index two.

If $q=3$, after changing signs the group is generated by $(1,1,1)/3$. Indeed every nonzero coordinate of a centred representative has magnitude $1/3$. Equality in the width inequality for the sum forces a common maximizing vertex and a common minimizing vertex for the three forms. In coordinates $U^Tx$ the lattice is
\[
                     \{(i,j,k)\in\Z^3:i+j+k\equiv0\pmod3\},
\]
by containment and equality of indices. The difference of the two vertices is $w(1,1,1)$, contradicting Lemma~\ref{chord} since $(1,1,1)$ belongs to this lattice.

We are left with index two. Let $\xi$ be the nonzero class. Since $\|\xi\|_1\ge1$, either three or two entries of $\xi$ are half-integral. In the coordinates $U^Tx$ the image lattice is
\[
                   \Gamma=\{v\in\Z^3:\xi\cdot v\in\Z\},
\]
again by containment and equality of indices. Write the image tetrahedron as $\tau+wK_0$ with $K_0\subset[0,1]^3$ of range one in each coordinate. Every nonzero form integral on $\Gamma$ has range at least one on $K_0$. This normalization concerns the vertices only. When seeking a lattice point we work in $\tau+wK_0$ with arbitrary $\tau$.

\subsection{Three half-integral coordinates}
In the original scale the lattice is the even-sum lattice. Every half of a sign vector $(\pm1,\pm1,\pm1)$ is integral on that lattice. In the normalized box the four sign forms, up to reversal, therefore have range at least 2. For each form select an edge joining its two extrema. If an edge is selected twice we treat it first. Otherwise the four edges form a simple graph on four vertices, which either contains a triangle or is a four-cycle.

\subsubsection{A repeated edge}
Orient the two forms to increase along the shared edge. Their signs can differ in only one place. If they differed in two places their sum would have range at most 2, whereas the increase along the edge is at least 4. The two equal signs force full variation in those coordinates, and the remaining coordinate is constant across the edge. By symmetries of the box the endpoints are
\[
                             (0,0,a),\quad(1,1,a).
\]
The remaining forms are $x-y\pm z$. If $0<a<1$, the difference of either form between a displayed endpoint and any point of the box is strictly less than 2 in absolute value. Both remaining ranges have to be attained between the other two vertices. Their $x-y$ values must then differ by 2 and their heights must coincide. This is incompatible with total height 1.

The only remaining heights are $a=0,1$. Reflecting the last coordinate if necessary, assume $a=0$. If the other two vertices supply both remaining ranges, they both have height 1 and their projections are $(1,0),(0,1)$. If a remaining range uses one displayed endpoint, its other endpoint is $(1,0,1)$ or $(0,1,1)$. For instance, $(1,0,1)$ gives range two for $x-y+z$. The value of $x-y-z$ is then zero at all three known points. Its range forces $(0,1,1)$ as the last vertex. Interchanging $x$ and $y$ gives the other case. We obtain four alternate corners of the cube.

\subsubsection{A triangle}
Suppose the selected edges are distinct and three form a triangle. Orient the triangle cyclically and choose the sign of each form to make it increase on its edge. Write $s_i$ for the sign vector on the edge from $v_i$ to $v_{i+1}$, with cyclic indices. Then
\begin{equation}\label{eq:cycsum}
  6\le\sum_i s_i\cdot(v_{i+1}-v_i)
      =\sum_i(s_{i-1}-s_i)\cdot(v_i-\tfrac12\bb)\le6 .
\end{equation}
Indeed neighbouring signs are neither equal nor opposite, and their difference has $\ell^1$-norm at most 4. Equality forces consecutive signs to differ in two places. After changing and permuting coordinates we may take the signs to be
$(+,+,+),(-,-,+),(-,+,-)$.
At each vertex the two nonzero entries of $s_{i-1}-s_i$ fix two coordinates of $v_i$. Requiring all three increments to equal 2 gives
\[
                          (0,a,0),\quad(1,1,a),\quad(1-a,0,1).
\]
The last form $x-y-z$ has value $-a$ at all three points. Its values on the box lie in $[-2,1]$. A range of at least 2 forces $a=0$ or $1$ and the opposite extreme corner. Again we obtain alternate corners.

In either of the preceding cases the three edges out of one corner form a basis of the even-sum lattice, since their determinant has absolute value 2. In these basis coordinates the original body is a translate of $w\conv(0,e_1,e_2,e_3)$. Increase each coordinate of the translating vertex to the next strictly larger integer. The sum of the increases is at most $3<w$, giving an interior lattice point.

\subsubsection{A quadrilateral}
Four distinct edges on four vertices with no triangle form a cycle. The same argument as \eqref{eq:cycsum}, now with 8 in place of 6, gives equality throughout. Up to signed permutations and the order of the cycle we may take the forms to be
\[
                 (+,+,+),\quad(+,-,-),\quad(-,+,-),\quad(-,-,+).
\]
For example, at the first vertex the two changed signs force $x=y=0$. If its height is $a$, the first increment forces the free coordinate of the next vertex to be $a$. Continuing around the cycle gives
\begin{equation}\label{eq:cycle}
                (0,0,a),\quad (a,1,1),\quad (1,0,1-a),\quad(1-a,1,0)
\end{equation}
with $0\le a\le1$.

Consider the two opposite edges in \eqref{eq:cycle} on which $y$ is constant. Write
\[
 b=1-a,\qquad D=a^2+b^2,\qquad S=(x+z)/2,\quad T=(x-z)/2 .
\]
In the $(S,T)$-plane the edges have a common projected midpoint and perpendicular direction vectors $u=(b,a),v=(a,-b)$. Restore the original scale and translation. With $C$ the projected midpoint and $y_0$ the lower height, the open section at height $y_0+s$, $0<s<w$, is
\[
                   C+\{\alpha u+\beta v: 2|\alpha|<w-s,\ 2|\beta|<s\}.
\]
For even integer $y$ the layer lattice is $\Z^2$, and for odd $y$ it is $\Z^2+(1/2,1/2)$. In each of the two lattices take the point nearest to $C$ coordinate by coordinate, and denote the errors by $\epsilon_0,\epsilon_1$. In each coordinate the two absolute errors sum to $1/2$.

Set $A_i=2|u\cdot\epsilon_i|/D$ and $B_i=2|v\cdot\epsilon_i|/D$. At the four vertices of the error square $[-1/2,1/2]^2$ one checks
$A_i+B_i\le 2\max(a,b)/D$, hence the same holds throughout by convexity. Also $B_i+A_{1-i}\le2\max(a,b)/D$, since
\[
   \frac D2(B_i+A_{1-i})\le
   \max(a,b)\bigl(\|\epsilon_i\|_1+\|\epsilon_{1-i}\|_1\bigr)=\max(a,b).
\] For $x=|a-b|$ the common bound is
\begin{equation}\label{eq:root}
       \frac{2(1+x)}{1+x^2}
        =1+\sqrt2-\frac{(1+\sqrt2)(x-\sqrt2+1)^2}{1+x^2}
        \le1+\sqrt2 .
\end{equation}

The chosen point on layer $y$ is interior exactly when the unknown lower height satisfies
\[
                    y-w+A_i<y_0<y-B_i,\qquad i=y\bmod 2 .
\]
By \eqref{eq:root} the intervals are nonempty. Consecutive intervals overlap, since both $B_i+A_{1-i}$ and $B_{1-i}+A_i$ are at most $1+\sqrt2<w-1$. Their endpoints tend to $\pm\infty$ with $y$, so their union is the real line. This produces an interior point for every placement of the tetrahedron.

\subsection{Two half-integral coordinates}
We may assume that $x+y$ is even on the lattice. Both $(x+y)/2$ and $(x-y)/2$ are integral forms and have normalized range exactly 1. The first forces the projected corners $00,11$ and the second forces $10,01$. In this order write the four heights as $a,b,c,d$, and let
\[
                              \Delta=|a+b-c-d|.
\]

We claim $\Delta\ge1$. For the standard simplex, the body of real forms of width at most 1 has volume 4. Partition it, up to boundaries, according to the least entry of $(0,x,y,z)$. Subtract this entry from each of the other three. The transformation has determinant $\pm1$ and takes each part onto the unit cube. For our normalized tetrahedron the edge determinant has magnitude $\Delta$, so this body of forms has volume $4/\Delta$. This is a centrally symmetric convex body. Its interior contains no nonzero point of $\Gamma^*$, since the minimum width of $K_0$ for this dual lattice is one. The covolume of $\Gamma^*$ is $1/2$. Minkowski's convex body theorem gives $4/\Delta\le8/2$, proving the claim.

If opposite corners attain both height extrema, take $a=0,b=1$. Then $\Delta\ge1$ gives $c=d=0$ or $c=d=1$. Reflecting and relabelling reduces to the first choice. The forms $y,z,z-x$ all have range one on the four vertices. Their matrix is unimodular on $\Z^3$ and the sum of the three forms is congruent to $x+y$ modulo two. Thus they take $\Gamma$ to the even-sum lattice, already excluded.

Otherwise the extrema can be labelled $a=0,c=1$, with $d>0,b<1$. The forms $z-(x+y)/2$ and $z-(x-y)/2$ have normalized value lists
\[
                  (0,b-1,1/2,d-1/2),\qquad (0,b,1/2,d+1/2).
\]
The first list must have minimum at most $-1/2$, the second maximum at least 1. Hence $b\le1/2\le d$. Set
\[
                      h=b,\qquad k=1-d,\qquad \Delta=2-h-k.
\]
In the lattice coordinates $S=(x+y)/2,\ T=(x-y)/2,\ z$, use $z-hS-kT$ as an auxiliary height. Its two level edges are parallel to the $S$ and $T$ axes respectively and have the same projected midpoint. The height difference is $\Delta/2$ in the normalized scale.

Return to the original scale, and write $(S_c,T_c)$ for the projected midpoint. If $\rho$ is the weight of the upper edge in a convex combination, the possible interior points over $S,T$ correspond to
\[
           \frac{2|T-T_c|}{w}<\rho<1-\frac{2|S-S_c|}{w}.
\]
Thus the open interval of $z$-coordinates has starting point and length
\begin{equation}\label{eq:fibre}
 \begin{aligned}
   &hS+kT+\Delta|T-T_c|+\text{constant},\\
   &\Delta\bigl(w/2-|S-S_c|-|T-T_c|\bigr).
 \end{aligned}
\end{equation}
To contradict hollowness it suffices to find integer pairs $S,T$ for which the intervals in \eqref{eq:fibre} cover the circle modulo 1.

Let $p,q$ be the distances of $S_c,T_c$ to nearest integers. Fix a nearest integer $T$. Use a nearest integer $S$ and the adjacent integer on the other side of $S_c$. The lengths are
\[
             A=\Delta(w/2-p-q),\qquad C=\Delta(w/2-1+p-q)
\]
and the starting points differ by $\pm h$. If $A>1$, the first interval alone covers the circle modulo one. If $C>1-h$, then $A\ge C$ and both lengths exceed the larger of the two gaps $h,1-h$ between the starting points. Again the circle is covered. Otherwise
\[
           \Delta(w-1-2q)=A+C\le2-h=\Delta+k\le\Delta+1/2 .
\]
This says $\Delta(w-2-2q)\le1/2$. Using $w>17/5$, $p,q\le1/2$ and $\Delta\ge1$ gives
\[
           \Delta<5/4,\qquad q>9/20,\qquad A>7\Delta/10 .
\]
Keep the nearest $S$ and change to the adjacent $T$ across $T_c$. The new length is $A'=A-\Delta(1-2q)$. If the original $T$ was below $T_c$, the starting point advances by $r=k+\Delta(1-2q)$. We have
\[
             0<r<5/8<A,\qquad r+A'=k+A>1
\]
since $1-2q<1/10$, $k\le1/2$ and $k\ge3/2-\Delta$ give
$k+A>3/2-3\Delta/10>1$. If the original $T$ was above $T_c$, take $r=1-k+\Delta(1-2q)$ modulo 1. Then
\[
      0<r<11\Delta/10-1/2<7\Delta/10<A,\qquad r+A'=1-k+A>1 .
\]
In either case the two intervals cover the circle, contradicting hollowness. This excludes index two and proves Proposition~\ref{basis}. \hfill$\square$

\section{Six directions on four labels}\label{s:roots}

We return to the extremum of Section~\ref{s:deform}. Proposition~\ref{basis} lets us use parity to determine the incidence relations among its minimum directions. The choices of vertices realizing the widths will then determine the shape of the tetrahedron.

\subsection{Parity}
Any two distinct unoriented minimum directions extend to a triple of independent minimum directions, by Corollary~\ref{atleastfive}. Thus their classes modulo 2 are nonzero and distinct. A triple is independent over $\R$ precisely when its classes are independent over $\mathbb F_2$, since its determinant is $0$ or $\pm1$. In the coordinates of any independent triple every minimum direction has entries in $\{0,1,-1\}$, by Cramer's rule.

All seven nonzero classes cannot occur. Otherwise, after changes of sign we could take the three vectors of support two to be
\[
                        e_1-e_2,\quad e_1-e_3,\quad e_2-e_3 .
\]
Indeed a plus sign in the last vector would give determinant of absolute value two. A direction of support three would have to lie in the span of $e_i-e_j$ and $e_k$ for each permutation $i,j,k$, by dependence modulo 2. Its three entries cannot be pairwise opposite.

\begin{lem}\label{six}
There is a lattice basis of linear forms $\phi_1,\phi_2,\phi_3$ such that, on putting $\phi_0=0$, the minimum directions are precisely
\[
                      \phi_i-\phi_j,\qquad 0\le i<j\le3 .
\]
\end{lem}
\begin{proof}
First suppose that there are five directions. Let $\alpha,\beta$ be the two missing nonzero classes and let $u$ represent $\alpha+\beta$. Addition of this class pairs the four remaining classes. Each pair, together with $u$, is dependent modulo two and therefore over $\R$. The two planes spanned by the pairs are distinct, since a plane over $\mathbb F_2$ contains only three nonzero vectors. In each plane the pair can be oriented as $v,v+u$, by extending $u,v$ to a basis and using the restriction on the entries.

Choose a nonzero $a$ annihilated by the first plane, and choose a nonzero $b$ perpendicular to any two support edges, one for each direction in the other pair. Then \eqref{eq:ab} holds. Lemma~\ref{rank} gives coplanarity, and in the square coordinates it gives $z(a)=0$. Thus $z$ belongs to the first plane. The same lemma says $b^T$ is proportional to $z$, so the two chosen edges are horizontal. Interchanging the planes gives both conclusions for the other pair. The intersection of the planes is the line through $u$, and $u$ is primitive. Hence $u=\pm z$, and every support edge of each of the four other directions is horizontal.

A horizontal support edge for $v$ is one for $v+z$ as well. If all four directions used only one edge, we could choose $b$ perpendicular to that edge and nonvertical, and take $a$ horizontal. This contradicts Lemma~\ref{rank}. There must therefore be two horizontal edges. By the last observation of Section~\ref{s:deform} they are opposite. Their heights differ by $w$ since $z$ is a minimum direction.

Suppose a common support edge for $v,v+z$ is the upper edge, with $v$ ranging from $m$ to $m+w$ on it. At each lower endpoint $v+z$ is at least its minimum on the upper edge. Thus $v$ is at least $m+w$, and hence equal to $m+w$. Joining either lower endpoint to the upper endpoint at value $m$ gives a nonhorizontal support edge. For a common lower edge the same argument with maxima gives the contradiction.

We have six directions. For the missing class $\eta$ choose independent classes $\alpha,\beta$ spanning a plane that avoids $\eta$. Representatives of $\alpha,\beta,\eta+\alpha+\beta$ give a lattice basis. The remaining classes are their pairwise sums. The sign argument above gives their pairwise differences, as asserted.
\end{proof}

\subsection{Extrema at the vertices}
Scale $K$ by $1/w$ for the moment. Write $d_{ij}=\max_{K/w}(\phi_i-\phi_j)$, so that
\begin{equation}\label{eq:tri}
          d_{ij}+d_{ji}=1\quad(i\ne j),\qquad d_{ik}\le d_{ij}+d_{jk}.
\end{equation}
At a vertex record $i\to j$ if the vertex realizes $d_{ij}$, for $i\ne j$. In all, twelve arrows must be recorded, possibly with repetitions. We may relabel the four forms and subtract the new $\phi_0$ from all of them. This operation preserves the lattice since the changes of coordinates in both directions are integral. Reflection reverses all arrows.

\begin{figure}[ht]
\centering\makebox[\linewidth][c]{%
\begin{picture}(398,80)
\put(0,0){\ink{1 J 1 j [] 0 d
.035 .395 .42 RG 1.05 w  39 65.59 m 39 32.41 l S 
.035 .395 .42 RG 0.6 w .035 .395 .42 rg  40.75 36.41 m 39 32.41 l 37.25 36.41 l h B 
.035 .395 .42 RG 1.05 w  45.3 70 m 92.7 70 l S 
.035 .395 .42 RG 0.6 w .035 .395 .42 rg  88.7 71.75 m 92.7 70 l 88.7 68.25 l h B 
.035 .395 .42 RG 1.05 w  45.3 65.59 m 92.7 32.41 l S 
.035 .395 .42 RG 0.6 w .035 .395 .42 rg  90.427 36.138 m 92.7 32.41 l 88.42 33.27 l h B 
.09 .24 .35 rg 41.3 70 m 41.3 71.27 40.27 72.3 39 72.3 c 37.73 72.3 36.7 71.27 36.7 70 c 36.7 68.73 37.73 67.7 39 67.7 c 40.27 67.7 41.3 68.73 41.3 70 c f
.09 .24 .35 rg 41.3 28 m 41.3 29.27 40.27 30.3 39 30.3 c 37.73 30.3 36.7 29.27 36.7 28 c 36.7 26.73 37.73 25.7 39 25.7 c 40.27 25.7 41.3 26.73 41.3 28 c f
.09 .24 .35 rg 101.3 70 m 101.3 71.27 100.27 72.3 99 72.3 c 97.73 72.3 96.7 71.27 96.7 70 c 96.7 68.73 97.73 67.7 99 67.7 c 100.27 67.7 101.3 68.73 101.3 70 c f
.09 .24 .35 rg 101.3 28 m 101.3 29.27 100.27 30.3 99 30.3 c 97.73 30.3 96.7 29.27 96.7 28 c 96.7 26.73 97.73 25.7 99 25.7 c 100.27 25.7 101.3 26.73 101.3 28 c f
.035 .395 .42 RG 1.05 w  175.3 70 m 222.7 70 l S 
.035 .395 .42 RG 0.6 w .035 .395 .42 rg  218.7 71.75 m 222.7 70 l 218.7 68.25 l h B 
.035 .395 .42 RG 1.05 w  175.3 65.59 m 222.7 32.41 l S 
.035 .395 .42 RG 0.6 w .035 .395 .42 rg  220.427 36.138 m 222.7 32.41 l 218.42 33.27 l h B 
.035 .395 .42 RG 1.05 w  175.3 28 m 222.7 28 l S 
.035 .395 .42 RG 0.6 w .035 .395 .42 rg  218.7 29.75 m 222.7 28 l 218.7 26.25 l h B 
.09 .24 .35 rg 171.3 70 m 171.3 71.27 170.27 72.3 169 72.3 c 167.73 72.3 166.7 71.27 166.7 70 c 166.7 68.73 167.73 67.7 169 67.7 c 170.27 67.7 171.3 68.73 171.3 70 c f
.09 .24 .35 rg 171.3 28 m 171.3 29.27 170.27 30.3 169 30.3 c 167.73 30.3 166.7 29.27 166.7 28 c 166.7 26.73 167.73 25.7 169 25.7 c 170.27 25.7 171.3 26.73 171.3 28 c f
.09 .24 .35 rg 231.3 70 m 231.3 71.27 230.27 72.3 229 72.3 c 227.73 72.3 226.7 71.27 226.7 70 c 226.7 68.73 227.73 67.7 229 67.7 c 230.27 67.7 231.3 68.73 231.3 70 c f
.09 .24 .35 rg 231.3 28 m 231.3 29.27 230.27 30.3 229 30.3 c 227.73 30.3 226.7 29.27 226.7 28 c 226.7 26.73 227.73 25.7 229 25.7 c 230.27 25.7 231.3 26.73 231.3 28 c f
.74 .29 .13 RG 1.05 w  305.3 70 m 352.7 70 l S 
.74 .29 .13 RG 0.6 w .74 .29 .13 rg  348.7 71.75 m 352.7 70 l 348.7 68.25 l h B 
.74 .29 .13 RG 1.05 w  305.3 65.59 m 352.7 32.41 l S 
.74 .29 .13 RG 0.6 w .74 .29 .13 rg  350.427 36.138 m 352.7 32.41 l 348.42 33.27 l h B 
.74 .29 .13 RG 1.05 w  305.3 32.41 m 352.7 65.59 l S 
.74 .29 .13 RG 0.6 w .74 .29 .13 rg  348.42 64.73 m 352.7 65.59 l 350.427 61.862 l h B 
.74 .29 .13 RG 1.05 w  305.3 28 m 352.7 28 l S 
.74 .29 .13 RG 0.6 w .74 .29 .13 rg  348.7 29.75 m 352.7 28 l 348.7 26.25 l h B 
.09 .24 .35 rg 301.3 70 m 301.3 71.27 300.27 72.3 299 72.3 c 297.73 72.3 296.7 71.27 296.7 70 c 296.7 68.73 297.73 67.7 299 67.7 c 300.27 67.7 301.3 68.73 301.3 70 c f
.09 .24 .35 rg 301.3 28 m 301.3 29.27 300.27 30.3 299 30.3 c 297.73 30.3 296.7 29.27 296.7 28 c 296.7 26.73 297.73 25.7 299 25.7 c 300.27 25.7 301.3 26.73 301.3 28 c f
.09 .24 .35 rg 361.3 70 m 361.3 71.27 360.27 72.3 359 72.3 c 357.73 72.3 356.7 71.27 356.7 70 c 356.7 68.73 357.73 67.7 359 67.7 c 360.27 67.7 361.3 68.73 361.3 70 c f
.09 .24 .35 rg 361.3 28 m 361.3 29.27 360.27 30.3 359 30.3 c 357.73 30.3 356.7 29.27 356.7 28 c 356.7 26.73 357.73 25.7 359 25.7 c 360.27 25.7 361.3 26.73 361.3 28 c f
}}
\lab{29}{70}{$0$}\lab{29}{28}{$1$}\lab{109}{70}{$2$}\lab{109}{28}{$3$}
\lab{159}{70}{$0$}\lab{159}{28}{$1$}\lab{239}{70}{$2$}\lab{239}{28}{$3$}
\lab{289}{70}{$0$}\lab{289}{28}{$1$}\lab{369}{70}{$2$}\lab{369}{28}{$3$}
\lab{69}{9}{Star}\lab{199}{9}{Path}\lab{329}{9}{Four arrows}
\end{picture}}
\caption{Arrows attained at a single vertex. The four labels refer to linear forms. The right-hand pattern is excluded by the deformation lemma.}\label{fig:e4}
\end{figure}
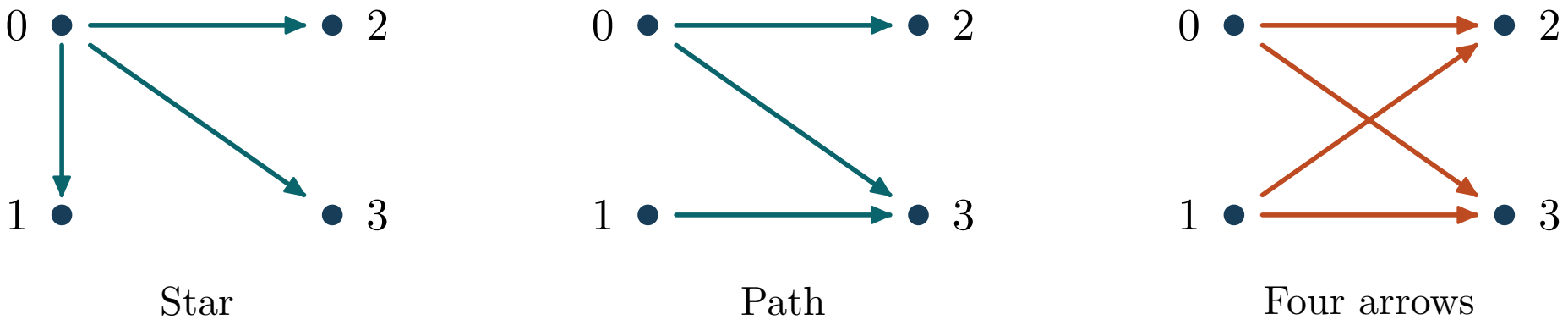

\begin{prop}\label{pattern}
Up to these operations, one of the following holds.
\begin{enumerate}
\item Each label $i$ has a vertex at which all three arrows from $i$ occur. These four vertices are distinct.
\item Writing $ij$ for $i\to j$, the complete lists at the vertices are
\begin{equation}\label{eq:path}
  (01,02,03),\quad (10,13,23),\quad (20,21,31),\quad (30,32,12).
\end{equation}
\end{enumerate}
\end{prop}

\subsection{Equality in a triangle inequality}
Equality for three distinct labels in \eqref{eq:tri} is equivalent to the presence of two consecutive arrows at one vertex. Indeed a maximizer of the sum must maximize both terms. After relabelling take the arrows to be $01,12$. Write the four forms in successive difference coordinates as $0,x,x+y,x+y+z$, with constants adjusted by translation. In this paragraph $z$ denotes the third new coordinate. We can arrange that
\[
                           x\ge0,\quad y\ge0,\quad x+y\le1 .
\]
The minima of $x,y$ are attained simultaneously, and the ranges of $x,y,x+y$ all have length one. Thus all three corners of the projected triangle are attained by vertices. With a translation in the last coordinate, write these vertices as
\[
                  A=(0,0,0),\quad B'=(1,0,-\beta),\quad C=(0,1,-\gamma).
\]
The widths in $z,z+y,z+x+y$ imply $0\le\beta\le\gamma\le1$.
Let $s_0,s_1,s_2$ be the values of these three forms at the fourth vertex. Then $s_0\le s_1\le s_2\le s_0+1$. The three vertices already chosen give
\[
        \ell=(-1,-\gamma,-\beta)\le (s_0,s_1,s_2)
                              \le h=(1-\gamma,1-\beta,1).
\]
The amounts still needed for unit width are $1-\gamma,\gamma-\beta,\beta$, respectively. At each positive deficit we must use an endpoint of the corresponding interval.

Extend each sequence by the rule $s_{i+3}=s_i+1$, and likewise for $\ell,h$. At a positive deficit $h_i>\ell_{i+2}$. Thus a choice of the upper endpoint cannot be followed by a lower endpoint in the next two places. All positive deficits must use the same side. There is at least one positive deficit, since the three sum to one. At a zero deficit we have $h_i=h_{i-1}$ and $\ell_i=\ell_{i+1}$. In the upper case, propagate forward from an attained upper endpoint using $s_{i-1}\le s_i\le h_i$. In the lower case, propagate backwards using $\ell_i\le s_i\le s_{i+1}$. The fourth vertex is consequently one of
\[
                  (\beta,\gamma-\beta,1-\gamma),\qquad
                  (\gamma-\beta,1-\gamma,-1).
\]
Substitution in the four forms gives outgoing stars at $0,1,2,3$, respectively, in the first case, and incoming stars at $2,0,1,3$ in the second. Additional ties do not affect this conclusion.

\subsection{Strict triangle inequalities}
There is now no label which both sends and receives an arrow at the same vertex. In particular there are at most four arrows at any vertex. We first exclude the last picture in Figure~\ref{fig:e4}.

Suppose $A$ carries every arrow from $\{0,1\}$ to $\{2,3\}$. Some other vertex $B'$ carries at least two of their reverses. If two of the reverse arrows are disjoint, then all four reverses occur at $B'$. Indeed the equality $d_{02}+d_{13}=d_{03}+d_{12}$ at $A$ gives $d_{20}+d_{31}=d_{30}+d_{21}$ by \eqref{eq:tri}. Attainment of both terms on either side forces attainment of both on the other, since the two sums of linear forms agree identically.

Thus two reverse arrows at $B'$ share a label $i$. For two of the three directions incident with $i$ we may use the same support edge $AB'$. Take a nonzero $b$ perpendicular to this edge and to any support edge for the third direction incident with $i$. Take a nonzero $a$ annihilated by all the differences among the other three labels. Lemma~\ref{rank} forces $a$ and both chosen edges to be horizontal. If all four reverse arrows were present, this would hold for each $i$. The three choices of $a$ for $i=1,2,3$ are the dual basis directions of $\phi_1,\phi_2,\phi_3$, which cannot all be horizontal. Nor can a second vertex carry two reverse arrows, for then $A$ would have two horizontal edges. In particular $B'$ cannot carry three reverse arrows, since any three contain a disjoint pair.

After possible reversal and relabelling, $B'$ carries $20,30$ and $C,D$ each carry a reverse arrow ending at 1. The arrow $10$ can occur only at $B'$, and $01$ only at $C$ or $D$. Hence the third direction incident with 0 has a support edge from $B'$ to $C$ or $D$. It cannot be horizontal since $AB'$ already is. This contradiction excludes four arrows.

\subsection{Partitioning the arrows}
The twelve ordered pairs must all occur. As each vertex carries at most three arrows, every vertex carries exactly three, with no repetitions. A triple with disjoint sets of sources and targets uses four labels. With one source or one target it is a star, and with two of each it is a path as in Figure~\ref{fig:e4}. Suppose all four are paths. There are only three partitions into two pairs, so two paths use the same partition, necessarily in opposite senses. Let the first go from $\{a,b\}$ to $\{c,d\}$, missing $ac$. Each of the other two paths must account for one orientation of $ab$ and one of $cd$, since neither pair crosses the partition and a path cannot contain both orientations. The one containing $ac$ must use $ab,dc$, leaving $ba,cd$ for the other. The path containing $ba,cd$ has sources $b,c$ and targets $a,d$. Its third arrow must be $ca$, since $bd$ was already used by the first path. The two paths on the original partition thus omit $ac$ and $ca$, respectively, and are exact reverses.

Between the two corresponding vertices, the identity
\[
          \phi_a-\phi_c=(\phi_a-\phi_d)+(\phi_b-\phi_c)-(\phi_b-\phi_d)
\]
gives a difference $1+1-1=1$ on the left. Thus $ac$ was already attained at the first vertex, a contradiction.

We may take an outgoing star at 0. Each of the remaining triples contains one arrow $i0$. Its two arrows on $\{1,2,3\}$ have the same source or the same target. These two possibilities cannot be mixed. Different centres would repeat an arrow, and equal centres would leave a pair of opposite arrows for the last triple. In the common-source case the source must be $i$, producing four stars. In the common-target case the target differs from $i$, so the three targets form a derangement of three letters. This gives \eqref{eq:path} and proves Proposition~\ref{pattern}.\hfill$\square$

\section{Four lattice points near the centroid}\label{s:translate}

The six widths determine two families of tetrahedra up to translation. To bring the lattice back into the problem, we enclose the centroid in a simplex with lattice vertices $p_0,\ldots,p_3$. If all four points fail to be interior, we get four inequalities, each involving one facet. Adding them with suitable weights removes the translation. For the first family the critical estimate will be a sum of three singular values.

\subsection{Four stars}
View the four forms as coordinates, modulo simultaneous addition of a constant. Let $\pi$ be orthogonal projection onto $H=\{x\in\R^4:\sum x_i=0\}$ and write $g_i=\pi e_i$, with indices running from $0$ to $3$. Since the differences with $\phi_0$ form a lattice basis, the lattice becomes $\pi\Z^4$. Put
\[
         D=\conv\{g_0,g_1,g_2,g_3\}=\{x\in H:x_i\ge-1/4\ \text{for all }i\}.
\]
At the vertex carrying the star from $i$, subtracting the $i$th coordinate from all four gives the entries $-d_{ij}$, with $d_{ii}=0$. Hence the columns of $-\pi d^T$ give the vertices at scale $1/w$. Subtracting their mean amounts to right multiplication by $\pi$. Since $d+d^T=\bb\bb^T-I$, the symmetric part of $-\pi d^T\pi$ on $H$ is $I/2$. In particular this operator is invertible. The actual tetrahedron has the form
\[
               y+wM^{-1}D,\qquad M^{-1}+(M^{-1})^T=I
\]
for its centroid $y$. Multiplication on the left by $M^T$ and on the right by $M$ gives $M^TM=M+M^T$. Thus $O=I-M$ is orthogonal.

Subtract the integer parts of the coordinates of $y$ and project back onto $H$. This changes $y$ by a lattice vector. Number the smallest fractional part 0 and put the others in decreasing order $1,2,3$. After subtraction of the smallest fractional part the last three numbers lie between 0 and 1 in decreasing order. Call these numbers $\alpha_1\ge\alpha_2\ge\alpha_3$. With $t_0=1-\alpha_1$, $t_1=\alpha_1-\alpha_2$, $t_2=\alpha_2-\alpha_3$ and $t_3=\alpha_3$ we obtain
\[
 y=\sum_{j=0}^3t_jp_j,\qquad p_0=0,\quad p_j=g_1+\cdots+g_j,\quad
 t_j\ge0,\quad\sum_jt_j=1.
\]
Hollowness ensures that none of the $p_j$ is interior. Hence for each $j$ some coordinate $i_j$ of $M(p_j-y)$ is at most $-w/4$. Writing $M=I-O$ gives
\begin{equation}\label{eq:star}
     w/4\le -g_{i_j}\cdot(p_j-y)+g_{i_j}\cdot O(p_j-y).
\end{equation}

\subsection{When the four facets are distinct}
Add \eqref{eq:star} over $j$. For each fixed $k$ the four differences $p_j-p_k$ are projections of sums of $0,1,2,3$ distinct unit vectors in cyclic order, since $\sum g_i=0$. Their smallest coordinates are $0,-1/4,-2/4,-3/4$ in some order. It follows that
\[
        \sum_j -g_{i_j}\cdot(p_j-p_k)\le 3/2 .
\]
Averaging over $k$ with weights $t_k$ bounds the first sum by $3/2$.

The second sum is $\tr(OT)$ where $T=\sum_j(p_j-y)g_{i_j}^T$. Since the $i_j$ are distinct, $\sum_jg_{i_j}=0$ and $g_{i_j}\cdot g_{i_k}=\delta_{jk}-1/4$. The terms containing $y$ therefore cancel, and with $\bar p=\tfrac14\sum_jp_j$ we obtain
\[
                     TT^T=\sum_j(p_j-\bar p)(p_j-\bar p)^T.
\]
The Gram matrix of these four centred vectors is
\[
          \frac1{16}\begin{pmatrix}
          5&-1&-3&-1\\-1&5&-1&-3\\-3&-1&5&-1\\-1&-3&-1&5
          \end{pmatrix}.
\]
It vanishes on $\bb$. On the span of $e_0-e_2$ and $e_1-e_3$ it acts by $1/2$, and on $(1,-1,1,-1)$ it acts by $1/4$. Hence $T$ has two singular values equal to $1/\sqrt2$ and one equal to $1/2$. A singular value decomposition bounds $\tr(OT)$ by their sum, since each diagonal entry of an orthogonal matrix is at most one. This gives
\[
                 w\le\frac32+\frac1{\sqrt2}+\frac1{\sqrt2}+\frac12=W .
\]

\subsection{When a facet is repeated}
This time average \eqref{eq:star} with weights $t_j$. For $j\ne k$ the minimum coordinates of the two vectors $\pm(p_j-p_k)$ add to $-1$. Pairing the terms $jk,kj$ bounds the first average by $\sum_{j<k}t_jt_k\le3/8$. Put $b_i=\sum_{j:i_j=i}t_j$ and $\bar g=\sum_i b_i g_i$. At most three $b_i$ are positive. Since $\sum_i b_i=1$ and $g_i-g_k=e_i-e_k$, the variance identity gives
\[
                  \sum_jt_j\|g_{i_j}-\bar g\|^2=1-\sum_i b_i^2\le2/3 .
\]
Each $p_j$ has squared distance $5/16$ from $\bar p$. The weighted mean minimizes the weighted sum of squares, so $\sum_jt_j\|p_j-y\|^2\le5/16$. We may subtract $\bar g$ in the second average, since $\sum_j t_j(p_j-y)=0$. Cauchy's inequality gives
\[
             \frac w4\le\frac38+\sqrt{\frac23\cdot\frac5{16}}<\frac W4 .
\]
This concludes the four-star case.

\subsection{One star and three paths}
In \eqref{eq:path} use $\phi_1,\phi_2,\phi_3$ as coordinates and translate the scaled tetrahedron so that $d_{0i}=d_{i0}=1/2$ for $1\le i\le3$. Set
\[
 \begin{aligned}
   (x,y,z)&=(d_{12},d_{23},d_{31})-(1/2,1/2,1/2),\\
        a&=-y-z,\qquad b=-z-x,\qquad c=-x-y .
 \end{aligned}
\]
The vertex with arrows $10,13,23$ is $(1/2,1/2-a,z)$. The missing arrow $20$ shows that $a>0$. Similarly $b,c>0$. The strict triangle inequality $d_{13}<d_{12}+d_{23}$ gives $a+b+c<1$. Put $d=(1-a-b-c)/2$. Subtracting the vertex $(-1/2,-1/2,-1/2)$ from the other three now gives the edge matrix
\begin{equation}\label{eq:E}
                   E=\begin{pmatrix}1&a+d&1-c\\
                         1-a&1&b+d\\c+d&1-b&1\end{pmatrix}.
\end{equation}
Write $F=2E$, $D=\det F$, let $N_1,N_2,N_3$ be the rows of $\adj F$, and put $N_0=-N_1-N_2-N_3$. In this notation $D>0$. For instance, expansion with $(a_1,a_2,a_3)=(a,b,c)$ gives
\[
 \det E=\frac{(1-d+d^2)(2+d)}{3}
       +\frac{1-d}2\sum_{i=1}^3\left(a_i-\frac{a+b+c}3\right)^2 .
\]

Return to the actual tetrahedron, whose edge matrix is $wE$. Translate its centroid $Y$ into the unit cube by a lattice vector. Start at $p_0=0$ and switch coordinates from 0 to 1 in decreasing order of the coordinates of $Y$, producing $p_1,p_2,p_3$. As before $Y=\sum_j t_jp_j$, $t_j\ge0$, $\sum_jt_j=1$. The barycentric coordinates of $p_j$ in the tetrahedron are
\[
                    \frac14+\frac{2}{wD}N_i\cdot(p_j-Y),\qquad 0\le i\le3 .
\]
Choose a nonpositive coordinate $i_j$ for each $j$. Taking the weighted sum and grouping $jk,kj$ gives
\begin{equation}\label{eq:rows}
 \frac{wD}{8}\le\sum_{j<k}t_jt_k(N_{i_j}-N_{i_k})\cdot(p_k-p_j)
           \le\sum_{j<k}t_jt_k R_{jk},
\end{equation}
where $R_{jk}$ is the range of the four values $N_i\cdot(p_k-p_j)$. Thus $R$ is symmetric with zero diagonal. The range bound is independent of the four choices of facet.

\begin{lem}\label{path}
For $a,b,c\ge0$, $a+b+c\le1$, and any of the six coordinate orders, we have
\[
            t^T(17D\bb\bb^T-20R)t>0
        \quad\text{for every nonzero } t\in[0,\infty)^4 .
\]
\end{lem}
\begin{proof}
The difficulty is that the extrema defining $R$ change with the parameters. The range of an average is at most the average of the ranges. To make this bound effective we first average over all orders of a fixed finite sample.

Let $F_1,\ldots,F_4$ be $F$ at the four triples
\[
                       (1,0,0),\quad(0,1,0),\quad(0,0,1),\quad(0,0,0).
\]
By \eqref{eq:E}, $F$ is their average with weights $a,b,c,1-a-b-c$. Draw independently from these four matrices three times. Form $J$ from column one of the first draw, column two of the second and column three of the third. By multilinearity of the determinant and bilinearity of the minors,
\[
                 \mathbb E\det J=D,\qquad \mathbb E\adj J=\adj F .
\]
We can sharpen the resulting range estimate without changing either expected value. Make twelve further independent draws. Conditional on a count vector $r=(r_1,r_2,r_3,r_4)$ of positive probability, the first three draws are an ordered sample without replacement from the fifteen positions. Indeed every order with these counts has the same probability. The formulas below define the same averages even for counts of probability zero. Taking the conditional average before computing the ranges reduces the loss in the convexity bound. The sample size fifteen suffices for the following test.

For these $m=15\cdot14\cdot13$ choices let $D_r$ and the three rows $N_{r,i}$ be the sums of the determinants and of the corresponding rows of the adjugates. Append the negative row sum as row zero. Define $R_r$ by taking ranges on these four rows, just as for $R$. If $q_r$ is the probability of the counts, we have
\[
                 D=\sum_r q_r D_r/m,\qquad
                 R_{jk}\le\sum_r q_r(R_r)_{jk}/m .
\]
Since $t_jt_k\ge0$, it suffices that $A_r=17D_r\bb\bb^T-20R_r$ be positive definite for each $r$.

The remaining test involves only integers. There are $\binom{18}3=816$ nonnegative quadruples of sum 15. For each $1\le i,j,k\le4$ take $u,v,s$ to be columns one, two and three of $F_i,F_j,F_k$, respectively. The multiplicity of this ordered triple is
\[
                       r_i(r_j-[j=i])(r_k-[k=i]-[k=j]),
\]
where brackets are indicators. Multiply the scalar $u\cdot(v\times s)$ and the vectors $v\times s,s\times u,u\times v$ by this multiplicity, then sum over $i,j,k$ to get $D_r$ and the three rows. In particular the total multiplicity is $m=2730$ even when some counts vanish. For each of the six chains $p_0,p_1,p_2,p_3$ compute $R_r$ and form $A_r$. The minima of the leading principal minors over the resulting $4896$ matrices are
\[
 \begin{array}{cr@{\qquad}cr}
 \text{order}&\text{minimum}&\text{order}&\text{minimum}\\ \hline
 1&221544&3&5428714928665600\\
 2&44831529600&4&15293550835041024000 .
 \end{array}
\]
All are strictly positive. Sylvester's criterion proves the lemma.
\end{proof}

\begin{proof}[Proof of Theorem~\ref{tet}]
If the assertion failed, the extremal tetrahedron constructed in Section~\ref{s:deform} would have width $w>\lambda\ge W$. Propositions~\ref{basis} and~\ref{pattern} and Lemma~\ref{six} reduce it to the two patterns considered above. Four stars give $w\le W$. For the second pattern, \eqref{eq:rows} and Lemma~\ref{path} yield
\[
                      wD\le4t^TRt<17D/5
\]
because $\sum t_j=1$. Thus $w<17/5<W$ in this case. Both conclusions contradict the choice of the extremum.
\end{proof}

\section{From five contacts to a finite list}\label{s:catalog}

We turn to Theorem~\ref{finite}. Throughout its proof assume that $K$ has width greater than $B$ and has contact set $P$ in the sense of Section~\ref{s:intro}. Each point of $P$ is exposed in $\conv P$, and a convex combination involving at least two distinct contacts with positive coefficients satisfies every facet inequality strictly. In particular the only lattice points of $\conv P$ are its vertices. The same argument at midpoints shows that the contacts are distinct modulo 2. In a lattice plane there are only four parity classes, so every five contacts span space.

The enumeration below uses the chord restriction on the tetrahedra contained in $\conv P$. This permits us to classify five points first, even when there are more contacts. Write $U=\{0,e_1,e_2,e_3\}$.

\begin{prop}\label{five}
If $K$ has contact set $P$ and $w(K)>B$, any five points of $P$ are equivalent to $U$ together with $e_1+e_2$ or with $(a,b,1)$ for one of the ten pairs
\[
\begin{gathered}
 (1,1),\ (1,2),\ (1,3),\ (1,4),\ (2,3),\\
 (2,5),\ (3,4),\ (3,5),\ (3,7),\ (5,8).
\end{gathered}
\]
Under the same assumptions, if $|P|\ge5$, then $P$ is equivalent to a member of the list in Appendix~\ref{app:list}.
\end{prop}

\subsection{Empty tetrahedra}
Take any four affinely independent contacts. The triangle spanned by the first three contains no further lattice point. Its two edges at one vertex generate the lattice in their plane. Otherwise a nonzero lattice point in their half-open parallelogram, or its reflection through the centre, belongs to the triangle and differs from the vertices. We can therefore complete the two edges to a lattice basis. Translation, a sign change and an integral shear put the points in the form
\[
                  0,\ e_1,\ e_2,\ (a,b,h),\qquad 0\le a,b<h .
\]
The integer $h$ is six times the volume, so Lemma~\ref{chord} gives $1\le h\le119$.

At integral height $m$ strictly between 0 and $h$ the horizontal section is a right triangle with lower corner $(ma/h,mb/h)$ and legs $1-m/h$. Rounding both coordinates of the corner up tests whether the section contains a lattice point. Thus emptiness is equivalent to
\begin{equation}\label{eq:empty}
           (-ma\bmod h)+(-mb\bmod h)>h-m\quad (1\le m<h),
\end{equation}
with residues in $[0,h-1]$.

For integers $u,v,m$ write $x=hu-am$, $y=hv-bm$. The coefficients
\[
                          (-m-x-y,x,y,m)/h
\]
sum to zero and express $(u,v,m)$ on the four points. If $r_+=\max(r,0)$ and
\begin{equation}\label{eq:long}
                 19\bigl((-m-x-y)_++x_++y_++m\bigr)\le7h
\end{equation}
for $m>0$, the positive and negative parts after multiplication by $L$ have the same mass at most one. Complete both to mass one at the origin. This gives two points of $K$ with difference $L(u,v,m)$, contrary to Lemma~\ref{chord}.

For each triple passing \eqref{eq:empty}, take $1\le m\le\lfloor7h/19\rfloor$. For each of $x,y$ try the corresponding residue in \eqref{eq:empty} and that residue minus $h$. Discard the triple as soon as \eqref{eq:long} holds. We need only the necessity of the surviving conditions. Of $\sum_{h=1}^{119}h^2=568820$ triples, $12\,707$ pass \eqref{eq:empty} and 47 survive the chord test. The latter are distributed as follows.
\[
 \begin{array}{c|rrrrrrrrr}
      h&1&2&3&4&5&7&8&10&13\\ \hline
      \text{number}&1&1&3&3&9&12&6&6&6
 \end{array}
\]

\subsection{The fifth contact}
Among five contacts choose four for which the absolute determinant of their edge vectors is as large as possible, and normalize them as above. For a fifth point $(i,j,k)$ let $r=hi-ak$, $s=hj-bk$. Its barycentric coordinates multiplied by $h$ are
\[
                           h-r-s-k,\quad r,\quad s,\quad k .
\]
The absolute values are the four determinants obtained by replacing one vertex at a time, hence at most $h$. It suffices to try $-h\le k\le h$ and integer $i,j$ within one unit of $ak/h,bk/h$, respectively. Append $-h$ to the four numbers to obtain an affine dependence. It must have at least two positive and two negative terms, since every contact is exposed. A zero coefficient is allowed.

For every independent four-subset in its inherited order, apply the preceding normalization and require membership in the list of 47 triples. More explicitly, let $u,v,w$ be the edge vectors at its first vertex. The components of $u\times v$ must be coprime. Use B\'ezout's identity to choose $b'$ with $\det(u,v,b')$ equal to the sign of $\det(u,v,w)$. Expressing $w$ in this basis and reducing its first two entries modulo $|\det(u,v,w)|$ gives the required triple. Changing the choice of $b'$ adds multiples of the height, so the residues are well defined. This leaves 196 ordered choices. In each case at least one of the five absolute determinants is 1. This is essential for the use of a common frame in what follows. For every four-subset of determinant $\pm1$ try all orders, sending its points to $0,e_1,e_2,e_3$, respectively. Two sets are equivalent if and only if the resulting lists of fifth points intersect. The 196 choices give precisely the eleven representatives in Proposition~\ref{five}, with 424 different positions for the extra point. The square pyramid occurs because the affine dependence may have a zero coefficient.

\subsection{Larger sets}
Keep $U$ fixed. Every further contact belongs to the same pool of 424 points. Extend in lexicographic order, adjoining one point at a time. Require distinct parities and require that deleting any one of the extra points gives a set in the previous list. For every five-subset sort the five absolute tetrahedral determinants, counting zero for a coplanar four-subset. Retain the set only if each such list occurs among the eleven representatives. The sorted determinants are invariant under lattice equivalence. We use them only as a necessary condition, so coincident lists cannot cause us to identify inequivalent sets.

For equivalence take all ordered affine lattice bases in each set, send each to $U$, and compare the smallest lexicographic images of the \emph{entire} sets. This gives
\[
\begin{array}{l|rrrr}
  \text{number of contacts}&5&6&7&8\\ \hline
  \text{sets containing the fixed frame}&424&2340&3976&2080\\
  \text{equivalence classes}&11&22&10&9 .
\end{array}
\]
This completes the enumeration in Proposition~\ref{five}.\hfill$\square$

The list consists of candidates. There is no need to decide which of them occur as contact sets at smaller width. We first treat the ordinary cube by an inequality that uses only its eight supporting planes.

\section{The eight corners of a cube}\label{s:cube}

\begin{prop}\label{cube}
If $K$ has contact set $\{0,1\}^3$, then $w_{e_i}(K)\le3$ for some $i$.
\end{prop}

A point with all three coordinates outside $[0,1]$ violates the supporting inequality at the corresponding corner of the cube. Thus the three planks $0\le x_i\le1$ cover $K$. To deduce a width bound one must compare their three different directions. The relative plank inequality in \cite[Theorem 1]{BK} would give $\sum_i1/w_{e_i}(K)\ge1$. Following \cite{BK}, we distinguish the two sides of each plank. The following elementary argument for three planks proves the required bound directly.

\begin{proof}
For each coordinate take the two functions $x_i-1,-x_i$, measuring signed excess on the two sides of the plank. Call the three pairs $I,J,K'$ and denote the mate of a side $A$ by $\bar A$. Each maximum is positive. Indeed, the midpoint of two corners on the same side is interior to $K$ and can be displaced a little outwards.

Suppose that all three widths exceed three. The two maxima in each pair add to the width minus one. Multiply both functions of each pair by a common factor in $(0,1]$ so that the three sums equal their original minimum $q>2$. Write $m_A$ for the resulting function and $a_A=m_A(x_A)$ for its maximum. Then
\[
                 a_A+a_{\bar A}=q,\qquad m_A+m_{\bar A}\ge-1 .
\]
A choice of sides $A,B,C$, one from each pair, specifies a corner. Its supporting plane has the three adjacent corners strictly on the inner side. Hence for some positive coefficients depending on that corner,
\begin{equation}\label{eq:corner}
                        \alpha m_A+\beta m_B+\gamma m_C\le0
                        \quad\text{on }K.
\end{equation}

\smallskip
\noindent\emph{Two simultaneous excesses.}
For sides $A,B$ of different planks, move along $[x_A,x_B]$ until the two excesses are equal as fractions of their respective maxima. More explicitly, set
\[
       d=a_A(a_B-m_B(x_A)),\qquad e=a_B(a_A-m_A(x_B)).
\]
Take $x_{AB}=(ex_A+dx_B)/(d+e)$ if $d+e>0$, and $x_{AB}=x_A$ otherwise. Put $r_{AB}=(a_Aa_B-de/(d+e))_+$, with the fraction taken as zero when $d=e=0$. When $r_{AB}>0$ we have
\[
              m_A(x_{AB})=r_{AB}/a_B,\qquad m_B(x_{AB})=r_{AB}/a_A .
\]
For arbitrary real $u,v$,
\begin{equation}\label{eq:pair}
 r_{AB}(u+v)^2\ge 2a_Aa_Buv+a_A m_B(x_A)u^2+a_B m_A(x_B)v^2 .
\end{equation}
Before taking the positive part the difference of the two sides is $(du-ev)^2/(d+e)$, with the same convention.

\smallskip
\noindent\emph{Balancing a pair of planks.}
For $I,J$ choose four weights $u_A,v_B$ by the equations
\begin{equation}\label{eq:balance}
 \begin{aligned}
 a_Au_A+\sum_{B\in J} r_{AB}(u_A+v_B)&=a_A &&(A\in I),\\
 a_Bv_B+\sum_{A\in I} r_{AB}(u_A+v_B)&=a_B &&(B\in J).
 \end{aligned}
\end{equation}
The coefficient matrix is positive definite, with quadratic form
\[
 Q_{IJ}=\sum_{A\in I}a_Au_A^2+\sum_{B\in J}a_Bv_B^2+
             \underbrace{\sum_{A\in I,\,B\in J}r_{AB}(u_A+v_B)^2}_{E_{IJ}} .
\]
The solution is unique. Summing each line gives $\sum_Aa_Au_A=\sum_B a_Bv_B=s$, say. Multiplying the equations by the corresponding unknowns and adding gives $Q_{IJ}=2s$. On the other hand, sum \eqref{eq:pair} over the four choices of $A,B$. Since $\sum_{B\in J}m_B(x_A)\ge-1$ and similarly for $A$, the diagonal terms in $Q_{IJ}$ absorb the possible negative squares. Thus $Q_{IJ}\ge2s^2$ and $s\le1$. Repeating for each pair gives
\begin{equation}\label{eq:six}
                   Q_{IJ}+Q_{JK'}+Q_{K'I}\le6 .
\end{equation}

\smallskip
\noindent\emph{Using the third plank.}
Write $z_{AB}=u_A+v_B$ and $F_{AB}=r_{AB}z_{AB}$, with the weights chosen for the corresponding pair. Apply \eqref{eq:corner} at $x_{AB}$ and multiply by $r_{AB}z_{AB}^2/\gamma$ to get
\[
 -r_{AB}z_{AB}^2m_C(x_{AB})\ge F_{AB}^2
              \left(\frac{\alpha}{\gamma a_B}+\frac{\beta}{\gamma a_A}\right).
\]
Both sides vanish if $r_{AB}=0$. Add the three cyclic inequalities. The two coefficients of squares involving $1/a_B$ contain reciprocal factors $\alpha/\gamma$ and $\gamma/\alpha$. Completing squares therefore bounds the right side below by
\[
            2F_{AB}F_{BC}/a_B+2F_{BC}F_{CA}/a_C+2F_{CA}F_{AB}/a_A .
\]
Now sum over the eight corners. The left side is at most $E_{IJ}+E_{JK'}+E_{K'I}$ by the bound on the sum of two opposite functions. Group the terms on the right according to the common side of each pair of factors. For example, if $u,v$ are the two weights of $A$ in its two pairs, \eqref{eq:balance} gives
$\sum_B F_{AB}=a_A(1-u)$ and $\sum_C F_{CA}=a_A(1-v)$. Thus $A$ contributes $2a_A(1-u)(1-v)$. Restoring the two diagonal squares for this side gives
\[
         a_A\{2(1-u)(1-v)+u^2+v^2\}
             =a_A\{1+(u+v-1)^2\}\ge a_A .
\]
Over all six sides the sum is at least $3q>6$, contrary to \eqref{eq:six}.
\end{proof}

\section{Varying the supporting planes}\label{s:geometry}

Fix one of the 51 remaining sets of contacts. At each contact the supporting plane still has two degrees of freedom. The main difficulty is to bound the width uniformly as all these planes turn. We begin with a case in which just one plane moves.

\subsection{An example with one moving plane}
\begin{figure}[ht]
\centering\makebox[\linewidth][c]{\begin{picture}(396,151)
\put(0,0){\ink{1 J 1 j [] 0 d
.09 .24 .35 RG 0.8 w [3 3] 0 d 39.538 24 m 88 132 l 152.615 24 l S 
.035 .395 .42 RG 1.15 w .87 .95 .945 rg [] 0 d 39.538 24 m 152.615 24 l 120.308 78 l 63.769 78 l h B 
.80 .85 .86 RG 0.8 w  88 20.4 m 88 141 l S 
.80 .85 .86 RG 0.6 w .80 .85 .86 rg  86.25 137 m 88 141 l 89.75 137 l h B 
.80 .85 .86 RG 0.7 w [3 3] 0 d 24.3 78 m 157.65 78 l S 
.74 .29 .13 RG 1.3 w [] 0 d 32 78 m 153.8 78 l S 
.09 .24 .35 rg 90.1 24 m 90.1 25.16 89.16 26.1 88 26.1 c 86.84 26.1 85.9 25.16 85.9 24 c 85.9 22.84 86.84 21.9 88 21.9 c 89.16 21.9 90.1 22.84 90.1 24 c f
.09 .24 .35 rg 125.1 42 m 125.1 43.16 124.16 44.1 123 44.1 c 121.84 44.1 120.9 43.16 120.9 42 c 120.9 40.84 121.84 39.9 123 39.9 c 124.16 39.9 125.1 40.84 125.1 42 c f
.09 .24 .35 rg 55.1 42 m 55.1 43.16 54.16 44.1 53 44.1 c 51.84 44.1 50.9 43.16 50.9 42 c 50.9 40.84 51.84 39.9 53 39.9 c 54.16 39.9 55.1 40.84 55.1 42 c f
.09 .24 .35 rg 90.1 42 m 90.1 43.16 89.16 44.1 88 44.1 c 86.84 44.1 85.9 43.16 85.9 42 c 85.9 40.84 86.84 39.9 88 39.9 c 89.16 39.9 90.1 40.84 90.1 42 c f
.74 .29 .13 rg 90.1 78 m 90.1 79.16 89.16 80.1 88 80.1 c 86.84 80.1 85.9 79.16 85.9 78 c 85.9 76.84 86.84 75.9 88 75.9 c 89.16 75.9 90.1 76.84 90.1 78 c f
.09 .24 .35 RG 0.8 w [3 3] 0 d 240.538 24 m 289 132 l 353.615 24 l S 
.035 .395 .42 RG 1.15 w .87 .95 .945 rg [] 0 d 240.538 24 m 353.615 24 l 323.426 74.459 l 265.838 80.382 l h B 
.80 .85 .86 RG 0.8 w  289 20.4 m 289 141 l S 
.80 .85 .86 RG 0.6 w .80 .85 .86 rg  287.25 137 m 289 141 l 290.75 137 l h B 
.80 .85 .86 RG 0.7 w [3 3] 0 d 225.3 78 m 358.65 78 l S 
.74 .29 .13 RG 1.3 w [] 0 d 233 83.76 m 354.8 71.232 l S 
.09 .24 .35 rg 291.1 24 m 291.1 25.16 290.16 26.1 289 26.1 c 287.84 26.1 286.9 25.16 286.9 24 c 286.9 22.84 287.84 21.9 289 21.9 c 290.16 21.9 291.1 22.84 291.1 24 c f
.09 .24 .35 rg 326.1 42 m 326.1 43.16 325.16 44.1 324 44.1 c 322.84 44.1 321.9 43.16 321.9 42 c 321.9 40.84 322.84 39.9 324 39.9 c 325.16 39.9 326.1 40.84 326.1 42 c f
.09 .24 .35 rg 256.1 42 m 256.1 43.16 255.16 44.1 254 44.1 c 252.84 44.1 251.9 43.16 251.9 42 c 251.9 40.84 252.84 39.9 254 39.9 c 255.16 39.9 256.1 40.84 256.1 42 c f
.09 .24 .35 rg 291.1 42 m 291.1 43.16 290.16 44.1 289 44.1 c 287.84 44.1 286.9 43.16 286.9 42 c 286.9 40.84 287.84 39.9 289 39.9 c 290.16 39.9 291.1 40.84 291.1 42 c f
.74 .29 .13 rg 291.1 78 m 291.1 79.16 290.16 80.1 289 80.1 c 287.84 80.1 286.9 79.16 286.9 78 c 286.9 76.84 287.84 75.9 289 75.9 c 290.16 75.9 291.1 76.84 291.1 78 c f
}}
\lab{100}{138}{$S$}\lab{301}{138}{$S$}
\lab{25}{70}{$3$}\lab{218}{78}{$3$}
\lab{88}{8}{$\lambda=0,\ \mu=0$}\lab{289}{8}{$\lambda=1/5,\ \mu=0$}
\lab{167}{24}{$x-y$}\lab{367}{24}{$x-y$}
\end{picture}}
\caption{Projection onto the $(x-y,S)$ plane. With $\mu=0$ the fifth plane turns about the marked point in this projection. The shaded region is the part retained.}\label{fig:e5}
\end{figure}
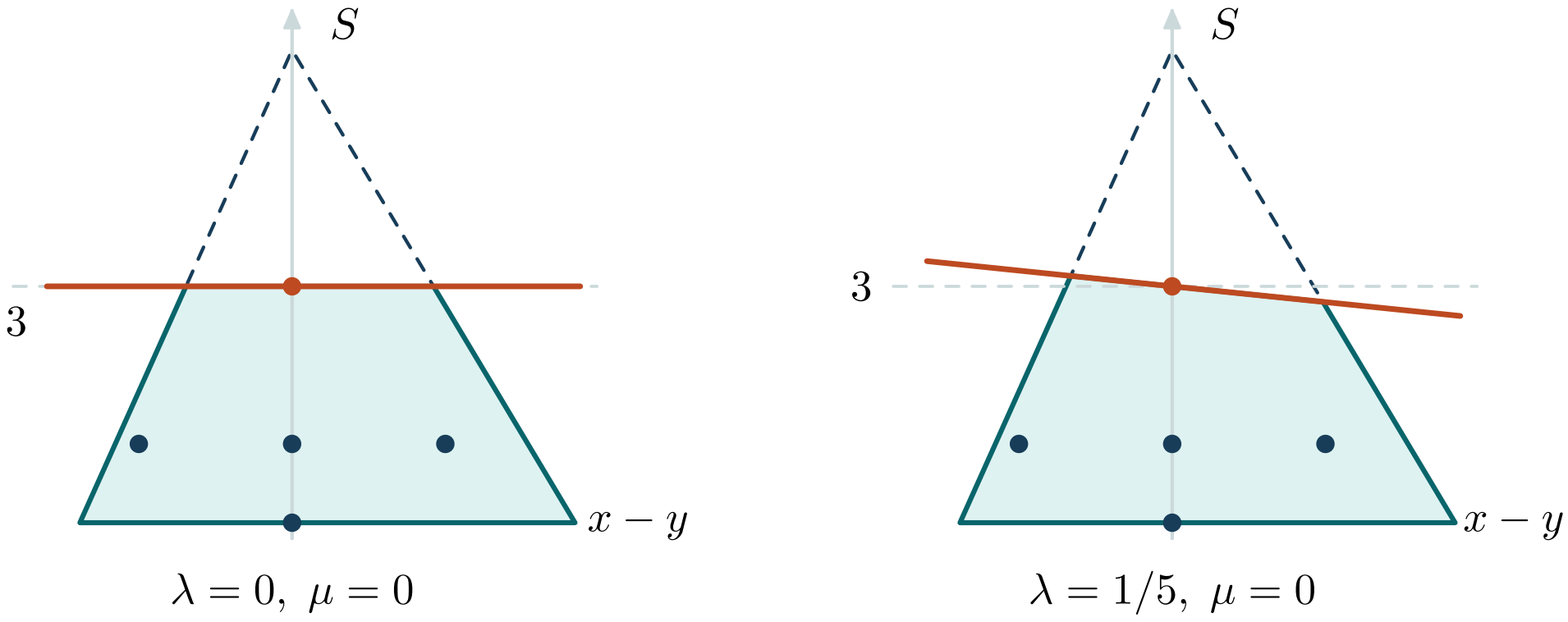

Consider the contacts $0,e_1,e_2,e_3,(1,1,1)$. Put $S=x+y+z$ and fix the four inequalities
\[
       S\ge0,\quad x+\tfrac12 y-z\le1,\quad
        y+\tfrac12 z-x\le1,\quad z+\tfrac12 x-y\le1 .
\]
Allow the fifth plane to vary according to
\[
           S+\lambda(x-y)+\mu(y-z)\le3,\qquad
                              |\lambda|+|\mu|\le1/5 .
\]
For $\lambda=\mu=0$ the planes $S=0$ and $S=3$ are parallel. The question is how far apart the two extreme values of $S$ can move as the upper plane turns (Figure~\ref{fig:e5}).

Omit the last plane. The resulting tetrahedron has apex $(2,2,2)$, and the vertices on $S=0$ are $(-4,14,-10)/13$ and its two cyclic permutations, by solving the pairs of tight inequalities. Consequently $|x-y|,|y-z|\le24/13$ everywhere in this larger tetrahedron. Restoring the last plane gives, for the entire range of parameters,
\[
              0\le S\le 3+\frac{24}{13}(|\lambda|+|\mu|)
                            \le\frac{219}{65}<B .
\]
The point of omitting the last plane was to bound the two terms that measure its tilt. When several planes move, we shall obtain a common enclosure by a different construction. It will play the same role as the larger tetrahedron in this example.

\subsection{The polygons of normals}
Let $P=\{p_1,\ldots,p_m\}$ be a candidate from Appendix~\ref{app:list}, $H=\conv P$ and $c=m^{-1}\sum p_i$. The centroid $c$ is interior to $H$. Normalize the outer normal at $p_i$ by $n_i\cdot(p_i-c)=1$. Define
\begin{equation}\label{eq:poly}
    F_i^0=\{n:n\cdot(p_i-c)=1,\ n\cdot(p_j-c)\le1\ (j\ne i)\}.
\end{equation}
This polygon is bounded because $H$ contains a ball about $c$. The actual inequalities for the other marks are strict. We have
\[
                         K=\bigcap_i\{x:n_i\cdot(x-p_i)\le0\}.
\]
In coordinates in which the first coordinates of the marks take just the values 0 and 1, $p_{i,1}-c_1\ne0$. Thus the last two coordinates of $n_i$ parametrize $F_i^0$ affinely. We recover the first coordinate from
\[
 n_{i,1}=\frac{1-n_{i,2}(p_{i,2}-c_2)-n_{i,3}(p_{i,3}-c_3)}{p_{i,1}-c_1}.
\]
The polygon vertices are obtained by intersecting pairs of boundary lines and checking the remaining inequalities. We call $n_i$ the $i$th row of the matrix of normals. At every stage we shall have polygons $F_i\subseteq F_i^0$ and a union $X$ of polytopes in ordinary space. Our two requirements, for every possible body represented at that stage, are
\begin{equation}\label{eq:invariant}
                 n_i\in F_i\quad\text{for all }i,\qquad K\subseteq X .
\end{equation}
The two inclusions will improve one another. A smaller polygon limits the points that can lie in $K$, while a narrow enclosure forces the planes to admit points in certain sections.

\begin{lem}\label{open}
A choice of normals giving contact set $P$ and width greater than $B$ has an open neighbourhood of such choices in the product of the normalizing planes.
\end{lem}
\begin{proof}
Strict inequalities at the other marks persist. The minimum on the unit sphere of $\max_i n_i\cdot u$ is positive by boundedness. It stays bounded away from zero under small perturbations, so all the polytopes are in one ball about $c$. Every lattice point in this ball outside $P$ violates some inequality strictly, and there are finitely many such points. Finally choose $0<t<1$ with $tw(K)>B$. The compact set $c+t(K-c)$ satisfies all inequalities strictly and remains inside every sufficiently small perturbation.
\end{proof}
Thus one can ignore a finite union of proper hyperplanes when initially subdividing the parameter space. In the subsequent estimates all regions can overlap on their boundaries.

\subsection{A first bound in ordinary space}
Take coordinates of the appendix, in which $U\subset P$. Replacing a vertex of $U$ by $x\in K$ gives $|x_i|\le6L^3<120$ by Lemma~\ref{chord}. We allow a unimodular change of coordinates with each row of $\ell^1$ norm at most three, to arrange the two values in the first coordinate required above. After this change the cube $[-365,365]^3$ suffices. We use the same letters for the transformed points. For every triple of marks impose the two linear inequalities
\begin{equation}\label{eq:strip}
                |\det(p_j-p_i,p_k-p_i,x-p_i)|\le6L^3 .
\end{equation}

Three further exclusions use hollowness, the chord bound and the normal polygons. Denote by $\cone V$ the nonnegative hull of $V$. We remove interiors of the following polyhedra, where the third line is used for each $i$.
\begin{align}
   &q+\cone(q-P) &&(q\in\Z^3,\ \|q\|_\infty\le3),\label{eq:q}\\
   &u+H+\cone(u+P-P) &&(u=Ld,\ d\text{ primitive},\ \|d\|_\infty\le3),\label{eq:ch}\\
   &\{x:v\cdot(x-p_i)\ge0\text{ for all }v\in\vertx F_i^0\} .\label{eq:pol}
\end{align}
Here $u+P-P$ means all $u+a-b$ with $a,b\in P$.

\begin{lem}\label{spatial}
The closed pieces left by these operations cover $K$.
\end{lem}
\begin{proof}
For $x$ in \eqref{eq:q}, rearrangement expresses $q$ as a convex combination of $x$ and marks, giving $x$ positive weight. Thus $x$ cannot be an interior point of $K$.

For \eqref{eq:ch} write $x=u+h+\sum\lambda_{ab}(u+a-b)$, with $h\in H$ and $\lambda_{ab}\ge0$. If $x\in K$, both
\[
            \frac{x+\sum\lambda_{ab}b}{1+\sum\lambda_{ab}},
      \qquad\frac{h+\sum\lambda_{ab}a}{1+\sum\lambda_{ab}}
\]
belong to $K$. Their difference is $u$, contradicting Lemma~\ref{chord}.

Finally, if \eqref{eq:pol} holds, then $n_i\cdot(x-p_i)\ge0$ by convexity of $F_i^0$. Again $x$ cannot be interior. In each case a closed cover of the interior covers its closure $K$.
\end{proof}

Here are details of the polyhedral operations. For a sum of a polytope and a finitely generated cone, every facet has two independent tangents among the differences of base vertices and the generating rays. Indeed, an exposed face is the sum of the exposed base face and the cone on the rays on which the form vanishes. Take cross products of pairs of candidate tangents. Orient a nonzero product to be nonpositive on the rays, if possible, and maximize it over the base. Keep the resulting supporting inequality when the tight tangents span a plane.

To subtract the interior of an intersection of half-spaces, take the inequalities in turn. At each step keep the outside part and pass the inside part to the next inequality. Both parts are closed. A cell which lies wholly on the outside of any one inequality can be retained as it stands. Denote the resulting finite union of bounded polytopes by $X$. We will continue to use $X$ for successive outer approximations.

All cuts use the same observation. In a three-dimensional cell the vertices after a cut are the surviving vertices and the intersections of crossing edges with the cutting plane. Two distinct vertices are adjacent if they lie on two common distinct facet planes. A new vertex inherits the common planes of its two endpoints and the cutting plane. A supporting plane incident with fewer than three remaining vertices cannot support a facet of a full-dimensional cell. Plane indices with this property can be released. Pieces of smaller dimension may be dropped in ordinary space. Indeed, the points of $\ints K$ off the finitely many cutting planes are dense in $K$, and all of them remain covered. In the space of normals, a segment or singleton arising in an estimate is retained whenever needed.

\subsection{When the first approximation suffices}
For a finite union $X$ put
\[
    m_d(X)=\min_{x\in X}d\cdot x,\qquad M_d(X)=\max_{x\in X}d\cdot x .
\]
Both extrema occur at vertices. If $M_d(X)-m_d(X)\le B$ for one nonzero integral $d$, this contradicts $w(K)>B$. For sixteen sets this happens immediately. For example, with the fifth point $(3,5,1)$ in Proposition~\ref{five} the first approximation gives $23/7$ in the third coordinate. The sixteen directions and the bounds are recorded in Appendix~\ref{app:list}. These are estimates on an outer approximation \emph{under} the assumption of large width. A smaller number in that column does not assert an unconditional bound of that size.

\subsection{Restricting the planes at lattice points}
Write $F_i\subseteq F_i^0$ for the polygon currently allowed in row $i$. For a lattice point $q\notin P$ there must be a row with
\begin{equation}\label{eq:out}
                           n_i\cdot(q-p_i)>0 .
\end{equation}
In a given row this is possible only if the maximum of $n\cdot(q-p_i)$ on $F_i$ is positive. If no row has a positive maximum, the entire product is excluded. If only one row has a positive maximum, cut its polygon by the closed half-plane obtained by weakening \eqref{eq:out}. For several possible rows we may instead divide according to the first row in a chosen order that excludes $q$. Impose the reverse weak inequality on each earlier row and the weak exclusion on the chosen row. After the last chosen row, test maxima on the part where all rows tried so far admit $q$. This part may be discarded only if every remaining maximum is nonpositive. All tests of maxima use polygon vertices.

Before the binary subdivisions we use this last operation to form initial products of polygons. One may use any finite collection of unmarked lattice points. We verify the exclusion at each point used, so the completeness of an independently chosen list of test points is immaterial. When testing a single product it is also valid to allow equality as a possible exclusion. This may weaken the test. In the other direction we may discard a product if one of the strict inequalities at a different mark is impossible throughout the corresponding polygon.

\subsection{From the polygons back to ordinary space}
If $x\in K$, then for each row the minimum of $n\cdot(x-p_i)$ on $F_i$ is nonpositive. We may replace $X$ by
\begin{equation}\label{eq:back}
 X\ \cap\ \bigcap_i\ \bigcup_{v\in\vertx F_i}
                   \{x:v\cdot(x-p_i)\le0\} .
\end{equation}
We apply this intersection one row at a time, keeping the first half-space and then the part of the second outside the first, and so on. Repeating a row with the same polygon has no effect on the set. The use of a union is essential. Different points of the outer approximation may be admitted by different vertices of the same polygon.

\subsection{A section forced by width}\label{s:section}
If the lower end of the projection of $X$ in a direction $d$ is known, a candidate of width greater than $B$ must extend far enough in the opposite sense. The position of a section between the two ends then restricts every supporting plane.

\begin{lem}\label{section}
Suppose $K\subseteq X$ and $w(K)>B$. For a nonzero integer $d$ take any rational $h$ with
\[
                  \max_{p\in P}d\cdot p<h\le m_d(X)+B .
\]
Let $V$ be the union of the vertex sets of the sections of the cells of $X$ by $d\cdot x=h$. Then $V\ne\varnothing$ and each $n_i$ belongs to
\begin{equation}\label{eq:union}
                  \bigcup_{v\in V}\{n\in F_i:n\cdot(v-p_i)\le0\}.
\end{equation}
\end{lem}
\begin{proof}
The maximum of $d$ on $K$ is strictly greater than $m_d(K)+B\ge h$, and $c$ is below the section. Some interior point $x$ of $K$ therefore lies in the section. In a cell containing $x$, express $x$ as a convex combination of vertices of its section. For each $i$ the linear function $n_i\cdot(\,\cdot\,-p_i)$ is negative at $x$, hence negative at some vertex of this section.
\end{proof}

We can enclose \eqref{eq:union} by a polygon using only the edges of $F_i$. Call an old vertex admissible if it belongs to at least one of the half-planes in \eqref{eq:union}. Keep all admissible vertices. On an edge with no admissible endpoint every one of the inequalities fails throughout. With two admissible endpoints the convex hull already contains the edge. With exactly one admissible endpoint retain the furthest point from it allowed by any of the inequalities. This suffices, since cutting a polygon by a single half-plane produces vertices only on old edges.

Represent a point $(y,z)$ of the parameter plane by a triple $(Y,Z,T)$ with $T>0$ and $(y,z)=(Y/T,Z/T)$. Interpolation of two such triples traces the edge monotonically. Indeed, in the ordinary affine combination the weights are multiplied by their respective positive denominators and then normalized to sum to one. For an admissible triple $a$ and an inadmissible one $b$, let the values of a homogenized inequality at these triples be $u<0<v$. The crossing has coefficient $v/(v-u)$ on $a$. The smallest such coefficient gives the furthest point. Rounding it \emph{down} to a multiple of $2^{-20}$ can only enlarge the retained interval. Equality at $a$ alone requires no new point.

For each of the sixteen integer pairs $(j,k)$ with $\max(|j|,|k|)\le2$ and at least one entry of absolute value one, take the maximum of $jy+kz$ at the retained points. Round this maximum \emph{up} to a multiple of $1/g$ and intersect $F_i$ with the corresponding half-plane. These closed inequalities contain \eqref{eq:union}. If no vertex was admissible, every half-plane in the union missed the polygon, so the union was empty. Thus every operation preserves all possible choices of actual planes.

\section{Width bounds for forty-seven contact sets}\label{s:account}

\subsection{Successive subdivisions}
A certificate for a product of normal polygons is a finite binary tree. An internal vertex specifies one row and a line cutting its polygon. Its two children refer to the two closed parts, each intersected with all restrictions already proved. A terminal vertex specifies a contradiction. Here and below, a generic choice means one outside the finitely many proper hyperplanes discarded when forming the initial products.

\begin{prop}\label{replay}
Suppose a finite collection of products covers all generic choices of actual normals for $P$ with $w(K)>B$. Start each product with an outer approximation as in Lemma~\ref{spatial}. Apply the restrictions of Section~\ref{s:geometry} at each vertex and check both children of every subdivision. Suppose each branch ends in one of the following ways.
\begin{enumerate}
\item A nonzero integer direction has outer width at most $B$.
\item A lattice point outside $P$ cannot be excluded.
\item Some polygon of normals is empty or cannot satisfy a strict contact inequality.
\item The remaining union in ordinary space is empty.
\item A section required by Lemma~\ref{section} is empty.
\end{enumerate}
Then no polytope with contact set $P$ has width greater than $B$.
\end{prop}
\begin{proof}
By Lemma~\ref{open} we may choose a counterexample off the exceptional hyperplanes. Its normals belong to some initial product. Follow the tree from this product, choosing at each cut a child containing the normals. The inclusions \eqref{eq:invariant} persist along the entire path. Since the tree is finite we reach a leaf, but none of the five conclusions can hold there.
\end{proof}

In particular, the direction giving a width bound may depend on the branch. No single lattice direction need work over the whole product.

\subsection{The common calculation}
For 46 of the 47 sets we can start in the same way. The square pyramid benefits from a separate subdivision at the apex.

The initial coordinate matrix has determinant $\pm1$, first row of range $[0,1]$ on the marks and row norms at most three as above. These properties are checked directly. We use both signs of a direction when taking sections. For the width tests take one sign, chosen lexicographically positive, of the primitive vectors $d$ with
\[
                    \|d\|_\infty\le7,\qquad w_d(H)\le3 .
\]
Only the validity of the directions used for upper bounds is required. Initial products are obtained by the first-excluding-row rule, with candidate sites in $[-2,2]^3\cap\Z^3$ outside $P$. In the course of the subdivisions further individual sites can be supplied. Their integrality and nonmembership in $P$ are checked before use.

For the current union $X$, write $l=m_d(X)$ and $h=M_d(X)$. The comparison with $B$ uses
\begin{equation}\label{eq:round}
                   \frac{\lceil sh\rceil-\lfloor sl\rfloor}{s}\le B ,
               \qquad s=2^{16}\ \text{or}\ 2^{28} .
\end{equation}
The rounding is outwards at both ends, so equality suffices. In eighteen of the thirty cases requiring subdivision we use $s=2^{16}$ and count a zero maximum in a row as a possible exclusion of a site. In three cases we keep $s=2^{16}$ but require a positive maximum, as in \eqref{eq:out}. In the other nine we use $s=2^{28}$, require a positive maximum and also test every changed polygon for strict contact. For the latter test the minimum of $n\cdot(p_j-p_i)$ over $F_i$ must be negative for each $j\ne i$. The minimizers may differ.

If no direction gives \eqref{eq:round}, take the eight smallest rounded widths, breaking ties by lexicographic order. In each orientation test the level
\[
                            \frac{\lfloor g(m_d(X)+B)\rfloor}{g}
\]
if it is strictly above all marks in that orientation. The denominator $g$ is fixed for each tree. The values used are $128,256,512,1024$. We then restrict the polygons by the construction in Section~\ref{s:section}. Up to four such rounds are used between subdivisions, with renewed tests at the lattice points and intersections \eqref{eq:back}. If a contradiction has not been reached, the tree supplies a line $g(jy+kz)=b$ in the parameters of one row, with $j,k,b$ integers, $|j|,|k|\le2$ and $(j,k)\ne(0,0)$. Its two closed sides must both be checked.

All these comparisons reduce to integer inequalities. For instance, \eqref{eq:round} becomes $577(\lceil sh\rceil-\lfloor sl\rfloor)\le1970s$. The signs of plane evaluations at rational points are computed in homogeneous coordinates with positive denominators. Each crossing with opposite signs uses an integer linear combination with coefficients given by the absolute evaluations at the opposite endpoints, followed by division by a common divisor. The verification uses arbitrary precision integers for the initial geometry and checked signed integer operations with double-length intermediate products for the subdivisions. Arithmetic overflow stops verification. The supplied subdivision specifies the cuts. Each width bound is computed anew.

\subsection{A complete subdivision with three cuts}\label{s:short}
Both a forced lattice point and an obstruction at a section occur for the eighth set in Table~\ref{tab:six} of Appendix~\ref{app:list}. In the coordinates $(y,-x-2z,z-y)$ its marks are
\[
             (1,3,1),\ (1,2,0),\ (0,0,0),\ (0,-2,1),\ (1,0,-1),\ (0,-1,0).
\]
The construction in Lemma~\ref{spatial} gives 364 cells. We begin with the whole product of the six polygons. Use the ten directions specified above and $g=128$. For the site test use the points in $\{-2,\ldots,2\}^3\setminus P$ for which no single row excludes the point weakly throughout its original polygon. This gives 58 sites.

Let $y_i,z_i$ be the last two entries of the normalized normal at mark $i$ in the displayed order, starting at 1. Only two expressions are cut,
\[
                         r=2y_1+z_1,\qquad t=y_3-z_3 .
\]
Cut at $r=1$, then on the upper side cut at $t=190/128$, and finally where both lower bounds hold cut at $r=193/128$. The table gives the outcomes. Coordinates refer to the transformed marks.
\[
\begin{array}{ll}
\text{Part of the product}&\text{Contradiction}\\ \hline
r\le1&\text{All planes admit }(0,0,1).\\
r\ge1,\ t\le190/128&\text{Row 4 fails at }-x_3=171/128.\\
1\le r\le193/128,\ t\ge190/128&w_{(1,0,1)}(K)< 8/3.\\
r\ge193/128,\ t\ge190/128&\text{Row 4 fails at }-x_3=181/128.
\end{array}
\]
Failure in a row means that no normal left in its polygon admits a point of the indicated section. In the third part the two bounds on $x_1+x_3$ in the final cover are
\[
                -\frac{635}{1207}\le x_1+x_3\le\frac{971686}{476569}.
\]
For these particular fractions we use the short, independent calculation in the supplement. It intersects the polygon separately with each half-plane in \eqref{eq:union}, taking the maximum of each of the sixteen forms on all the resulting vertices before rounding upwards. It therefore needs no rounding of the positions on edges. The general calculation with rounding gives the same sequence of terminal reasons.

\subsection{The square pyramid}
Here it is convenient to exploit the eight symmetries of the base. Order the marks as
\[
                      000,\quad100,\quad110,\quad010,\quad001 .
\]
A symmetry of the unit square in the plane $z=0$ has the form $v\mapsto Av+t$ with $A$ a signed permutation matrix. Its extension $(v,z)\mapsto(Av+(1-z)t,z)$ fixes the apex and is an affine lattice automorphism. On the first two entries of the apex normal its action is a signed permutation. We can therefore impose $n_x\ge n_y\ge0$ there. Separate the ratios $n_y/n_x$ by the successive endpoints
\[
        0,\ \frac14,\ \frac13,\ \frac25,\ \frac37,\ \frac12,\
                  \frac35,\ \frac58,\ \frac23,\ \frac34,\ 1 .
\]
These are closed sectors defined by multiplication by $n_x$, so they also include the origin. Within them apply \eqref{eq:out} using 129 specified lattice points. The ten subdivisions have $22\,419$ vertices in all and produce $15\,154$ products before merging. We cover these by $2623$ generally larger products. Containment is checked in each row on every vertex of the original polygon. Enlarging a product can only make its exclusion harder.

For this set use $[-121,121]^3$ without the coordinate change, take $q\in\{-2,\ldots,3\}^3$ in \eqref{eq:q}, and keep the three other restrictions \eqref{eq:strip}, \eqref{eq:ch}, \eqref{eq:pol}. They give $1139$ cells with $7087$ vertex and $10\,775$ edge occurrences, counted separately in each cell. The $13\,115$ row polygons in the products have $44\,151$ vertices. Use the last two entries of each normal as before. The site test requires a positive maximum. The width comparisons use 49 primitive directions, $s=2^{16}$ and $g=128$. Of the $4\,207\,907$ vertices in these trees, $2\,102\,642$ are subdivisions, $1\,216\,371$ give a width bound and $888\,894$ exclude a row of normals. The argument here uses the assumption that the five displayed marks are the only lattice points of $K$.

\subsection{Results of the finite calculation}
The appendix gives the individual representatives and the sizes of the checks. Table~\ref{tab:totals} collects the counts. A direct bound refers to a set for which the first approximation already suffices. Only the other sets contribute to the last two columns.

\begin{table}[ht]
\centering
\caption{Width exclusions for 47 contact sets. One tree starts at each initial product.}\label{tab:totals}
\small
\begin{tabular}{@{}lrrrr@{}}
\toprule
Contacts & Sets & Direct bounds & Products & Tree vertices\\
\midrule
Five, triangular bipyramid&10&3&1\,636&1\,401\,202\\
Five, square pyramid&1&0&2\,623&4\,207\,907\\
Six&20&7&722&6\,019\,080\\
Seven&9&3&57&1\,429\,255\\
Eight&7&3&4&119\,292\\
\midrule
Total&47&16&5\,042&13\,176\,736\\
\bottomrule
\end{tabular}
\end{table}

For each tree the two parts are read recursively, starting with the entire product. A terminal assertion is recomputed on the current domains. For a large tree one can evaluate its subtrees separately. Each calculation starts at the original product and repeats the cuts on the path to that subtree. A check that reassembling the parts recovers every instruction, with agreement on every shared cut, ensures full coverage. A complete binary tree with $b$ subdivisions has $2b+1$ vertices. For the collection this gives $6\,585\,847$ subdivisions and $6\,590\,889$ terminal vertices. The identity is a check on the counts. Coverage follows from the actual two-sided subdivisions in Proposition~\ref{replay}.

\begin{prop}\label{intermediate}
Under the hypotheses of Theorem~\ref{finite}, if $w(K)>B$, the contact set is equivalent to one of the four sets in \eqref{eq:four}.
\end{prop}
\begin{proof}
Proposition~\ref{five} leaves 52 sets. Proposition~\ref{cube} excludes the ordinary cube. The sixteen direct bounds and the thirty-one sets checked by subdivision in Table~\ref{tab:totals} exclude 47 others by Lemma~\ref{spatial} and Proposition~\ref{replay}. For the prism in Table~\ref{tab:six}, the last set in Table~\ref{tab:seven} and the penultimate set in Table~\ref{tab:eight}, apply
\[
                        (x,y,z)\longmapsto(x+y+z,y,z) .
\]
For the remaining octahedron use
\[
                        (x,y,z)\longmapsto(1-x-y-z,x+z,y+z).
\]
Both changes are affine lattice automorphisms. The images are exactly the four sets in \eqref{eq:four}.
\end{proof}

\section{Lattice points near the four contact sets}\label{s:last}

The four sets in Figure~\ref{fig:four} all come from a unit cube. For the octahedron, one can decide whether there is an extra lattice point by inspecting just eight sites. For $P_8$ even this test disappears, since the marks already exhaust the parity classes. We first turn these observations into a criterion involving finitely many points and directions.

\subsection{A finite criterion}
Use the coordinates of \eqref{eq:four}. Write $C=[-120,120]^3$ and, for each of the four sets, let $\mathcal D(P)$ consist of one sign of each primitive $d$ with $w_d(\conv P)\le3$. Each set contains a difference equal to each coordinate vector, so these directions belong to $[-3,3]^3$. Let $\mathcal L(P)$ be the following set of sites. The notation $\operatorname{perm}(v)$ denotes all distinct permutations of the coordinates of $v$.
\[
\begin{aligned}
 \mathcal L(P_{\rm pr})&=\{-120,\ldots,120\}\times\{(1,1),(1,-1),(-1,1)\},\\
 \mathcal L(P_{\rm oct})&=\{000,111\}\cup\operatorname{perm}(0,0,2)
                                      \cup\operatorname{perm}(-1,1,1),\\
 \mathcal L(P_7)&=\{111\}\cup\operatorname{perm}(-1,1,1),\\
 \mathcal L(P_8)&=\varnothing .
\end{aligned}
\]
Counting primitive vectors of positive lexicographic sign in the indicated cube gives
\[
 \begin{array}{c|rrrr}
 P&P_{\rm pr}&P_{\rm oct}&P_7&P_8\\ \hline
 |\mathcal D(P)|&37&37&28&21\\
 |\mathcal L(P)|&723&8&4&0 .
 \end{array}
\]
To use these lists we must also make sure that the intersection of the chosen half-spaces is bounded. This is the reason for the auxiliary cube $C$.

\begin{prop}\label{lasttest}
Let $P$ be one of the four sets, with $c$ the mean of its points. There exists a polytope of width greater than $B$ with contact set $P$ if and only if the following system is feasible. Take unknown normals $n_i$ and, for each $d\in\mathcal D(P)$, two unknown points $x_d^+,x_d^-$ in $\ints C$. Require
\begin{align}
    n_i\cdot(p_i-c)&=1,\qquad n_i\cdot(p_j-c)<1\quad(j\ne i),\label{eq:lastmarks}\\
     \max_i n_i\cdot(q-c)&>1 \qquad(q\in\mathcal L(P)),\label{eq:lastsites}\\
     n_i\cdot(x_d^\pm-c)&<1\qquad(i=1,\ldots,|P|),\label{eq:lastin}\\
                    d\cdot(x_d^+-x_d^-)&>B\qquad(d\in\mathcal D(P)).\label{eq:lastwidth}
\end{align}
\end{prop}

We prove the assertion about sites first, independently of the choice of the points in \eqref{eq:lastin}.

\begin{lem}\label{sites}
Let $J$ be a convex set containing $P$, and assume that each $p_i$ lies on a supporting plane of $J$ on whose inner side every other mark lies strictly. If $J\cap C$ contains a lattice point outside $P$, it contains a point of $\mathcal L(P)$.
\end{lem}
\begin{proof}
Write $H=\conv P$. Its only lattice points are the marks. This is immediate for the subsets of the unit cube. For $P_8$ the last two coordinates of a lattice point fix one of four corners of the projected square. The four corresponding fibres are unit segments with integral endpoints.

Among the extra lattice points choose $q$ of least Euclidean distance to $H$. For $k\ge2$ and $a\in(k-1)H$ the point
\begin{equation}\label{eq:descend}
                             r=\frac{q+a}{k}
\end{equation}
lies in $J\cap C$ and its distance to $H$ is at most $1/k$ times that of $q$. It cannot be a mark. Indeed, if $r=p_i$, the supporting plane there forces $a/(k-1)=p_i$, and then $q=p_i$. Thus $r$ cannot be a lattice point. Taking $k=2$ shows that $q$ has parity different from every mark. For $P_8$ this already rules out $q$.

For $P_{\rm pr}$ we have $H=[0,1]\times\{(y,z):y,z\ge0,\ y+z\le1\}$. The last two coordinates of $q$ are odd. For any $k\ge2$ let $a_i$ be the least nonnegative residue of $-q_i$ modulo $k$. If either of the last two coordinates has absolute value at least two, use this absolute value for $k$. One of $a_2,a_3$ vanishes and the other is at most $k-1$. This makes \eqref{eq:descend} an integer point, a contradiction. If both coordinates are $-1$, take $k=3$ to get $a_2=a_3=1$, with the same consequence. The remaining possibilities are precisely those in the first list.

For $P_7$ the hull is $[0,1]^3\cap\{x:\sum x_i\le2\}$. All coordinates of $q$ are odd. If one has absolute value $k\ge2$, the residue construction gives one zero and two entries at most $k-1$. Their sum is at most $2(k-1)$, again impossible. Each coordinate is now $\pm1$. If two or more are negative, $k=3$ gives sum at most four. Thus at most one coordinate is negative, as asserted.

For the octahedron make the affine change
\[
                  X_i=1-\sum_{j\ne i}x_j,\qquad 1\le i\le3 .
\]
The linear part has determinant $-2$ and the image of $\Z^3$ consists of the integer triples of odd sum. The six marks become $\pm e_i$, and their hull is the unit ball in $\ell^1$. The prohibition of \eqref{eq:descend} is affine invariant if the lattice and the set $C$ are transformed along with the points.

Write $Q'$ for the image of $q$, with absolute coordinate values $a\ge b\ge f$ in decreasing order. Their sum is odd. If $a\ge b+f$, then $a\ge b+f+1$ and $a\ge2$, since $Q'$ is not a mark. Let $v$ be the signed coordinate vector of its largest entry. Then $\|av-Q'\|_1=b+f\le a-1$. Formula \eqref{eq:descend} with $k=a$ would give the mark $v$, a contradiction.

It follows that $a<b+f$, so $f\ge1$. Let $v$ be the sign vector of $Q'$. If $b\ge2$, then
\[
                         \|bv-Q'\|_1=a-f\le b-1 .
\]
Now \eqref{eq:descend} with $k=b$ gives $v$, an integer triple of odd sum, again impossible. Hence $b=1$ and $a=b=f=1$. The inverse images of these eight sign vectors are precisely the sites displayed for $P_{\rm oct}$.
\end{proof}

\begin{proof}[Proof of Proposition~\ref{lasttest}]
In each plane $x_i=0$ there are three marks forming a triangle of normalized area one. For $P_8$ one may use the same triangles as for $P_7$. Thus \eqref{eq:strip} puts any hollow body containing $P$ with width greater than $B$ strictly inside $C$. Given a polytope realizing such a width, take normalized facet normals. Move each pair of extremizers in the finitely many directions slightly towards $c$. This gives the required strict inequalities.

Conversely let $J$ be the intersection of the half-spaces $n_i\cdot(x-c)\le1$, and put $K=J\cap C$. It contains $H$ and has nonempty interior. Lemma~\ref{sites} and \eqref{eq:lastsites} give $K\cap\Z^3=P$, with every mark on the boundary. For $d\in\mathcal D(P)$, \eqref{eq:lastin}--\eqref{eq:lastwidth} give $w_d(K)>B$. In every other primitive direction the integral width of $H$ is at least four. Therefore $w(K)>B$. Lemma~\ref{chord} and the same coordinate triangles put $K$ in $\ints C$. No face of $C$ is used. Indeed a point of $J$ outside $\ints C$ would give a point of $K$ on $\partial C$ by joining it to $c$. Thus $J=K$, and \eqref{eq:lastmarks} gives precisely the required facets and contacts.
\end{proof}

\subsection{The octahedral symmetry}
The eight sites admit a useful further description. In the coordinates $X$ of Lemma~\ref{sites}, normalize the plane at $\sigma e_i$ to
\[
                  \sigma X_i+\alpha X_j+\beta X_k\le1 ,
                   \qquad \{i,j,k\}=\{1,2,3\},\quad \sigma=\pm1 .
\]
The other contacts give $|\alpha|,|\beta|<1$. By openness one may assume $|\alpha|\ne|\beta|$. At a corner $s\in\{\pm1\}^3$, this plane can exclude $s$ only if $\sigma=s_i$. In that case the sign of $\alpha s_j+\beta s_k$ is decided by the coefficient of larger absolute value. Each of the six planes therefore specifies just a coordinate different from $i$ and a sign.

There are $4^6$ choices. To check the count, for each map $(i,\sigma)\mapsto(j,\tau)$ with $i\ne j$, retain it if for every $s$ some $(i,s_i)$ has image $(j,s_j)$. This leaves $1024$ choices. Apply each permutation and each independent change of signs simultaneously to the source and target signed coordinates. They preserve the odd-sum lattice. The orbits consist of two of size 8, twelve of size 24 and fifteen of size 48, for a total of 29. This reduction concerns the signs only. The sizes of the two coefficients in each plane still affect the width.

Proposition~\ref{lasttest} describes a sufficient as well as necessary system. For the upper bound we are free to use only some of its necessary conditions, or to add others. In particular, a lattice point redundant for the full system can force an immediate cut of a polygon when all but one plane already admit it. This explains why the site counts in Table~\ref{tab:final} differ from the sizes of $\mathcal L(P)$. The directions in that table do correspond to $\mathcal D(P)$, after the change of coordinates.

\section{The four width bounds}\label{s:finish}

A symmetry of the contact set permutes the supporting planes. If it carries one region of possible normals into a region on which we have already bounded the width, the same bound holds throughout the first region. The order matters. Even a sequence of proper subdivisions could lead back, by symmetry, to the region from which we started.

\subsection{Regions of supporting planes}
Use the representatives of Appendix~\ref{app:list}. Until we return to ordinary space, it is convenient to use normals up to positive scalar multiplication. For each $p\in P$ set
\[
                  C_p=\{n:n\cdot(p-q)\ge0\text{ for all }q\in P\}.
\]
These are pointed cones, since the differences of the marks span space. Every nonzero element satisfies $n\cdot(p-c)>0$, where $c$ is the mean of the marks. Thus the slice at value one is precisely the polygon of \eqref{eq:poly}.

We start with the product of the cones. At each step choose $p\in P$ and $v\in\Z^3\setminus\{0\}$. Keep separately the two regions given by
\begin{equation}\label{eq:two}
                   n_p\cdot v\ge0,\qquad n_p\cdot v\le0 .
\end{equation}
Denote the choices by $0,1$ in that order. A region is specified by the successive choices from the whole product, with the plane and vector at each step supplied by the subdivision. A zero value belongs to \emph{both} regions.

\begin{ex}\label{ex:prism}
Consider the prism, in the coordinates
\[
               P=\{e_3-e_1,e_2-e_1,0,e_3,e_2,e_1\}.
\]
Here is one of the exclusions after just four cuts. Write $a=e_3-e_1$ and $q=e_3-e_2$. The four inequalities are
\[
 \begin{array}{ll}
 n_0\cdot(e_2-e_3)\ge0, & n_a\cdot(e_1-e_2)\le0,\\
 n_{e_1}\cdot(e_3-e_2-e_1)\le0, & n_{e_3}\cdot(-e_2)\le0 .
 \end{array}
\]
They say exactly that $q$ lies on the inner side, possibly on the boundary, of the four corresponding planes. For $p=e_2-e_1$ we have $p+q=a+0$, and for $p=e_2$ we have $p+q=e_3+0$. In both cases $n_p\cdot(q-p)\le0$ follows by adding two defining inequalities of $C_p$. Thus all six planes admit $q$. Since $q\notin P$, no polytope with this contact set is represented in the region.
\end{ex}

\subsection{Inclusion under a symmetry}
Let $x\mapsto Ux+t$ be an affine lattice automorphism permuting the marks by $\sigma$. The normal at $\sigma(p)$ of the image is $U^{-T} n_p$. Therefore the condition $n'_{\sigma(p)}\cdot v\ge0$ on the image is just
\begin{equation}\label{eq:carry}
                            n_p\cdot U^{-1}v\ge0
\end{equation}
on the source. A negative sign can be absorbed into $v$.

For instance, the prism in Example~\ref{ex:prism} is preserved by the involution
\[
                 (x,y,z)\longmapsto (x+y+2z-1,y,1-y-z).
\]
It sends $0$ to $a$ and its linear part sends $e_2-e_3$ to $e_2-e_1$. Hence the first restriction in the example becomes the second. Such comparisons only involve the planes. The spatial approximations used to prove a bound on the image can be chosen independently of those on the source.

We explain how to check an inclusion even when some cones have empty interior. Take every pair of independent defining vectors for the current cone at $p$, including the restrictions already made. Take both signs of their cross product and retain a vector if it satisfies all the defining inequalities. Test \eqref{eq:carry} on every vector retained. Indeed a pointed polyhedral cone is generated by its extreme rays, and at a nonzero point of an extreme ray at least two linearly independent inequalities are tight. Otherwise a small movement in two opposite directions transverse to the ray within the tight planes would be possible. This argument also applies when the cone has dimension one or two. The zero cone needs no test. The same procedure with $v=p-q$ and the identity matrix verifies a forced lattice point as in Example~\ref{ex:prism}.

There is a second, dual check. Write the source inequalities in a row as $n\cdot a_i\ge0$. To prove $n\cdot b\ge0$ it suffices to exhibit
\[
                   D b=r_1a_i+r_2a_j+r_3a_k,\qquad
                   D>0,\quad r_1,r_2,r_3\ge0 .
\]
For an independent triple one obtains integer coefficients by Cramer's rule, using the absolute determinant for $D$. We found such expressions for all $380\,279$ inequalities needed for the images and all $2260$ inequalities for the forced points in Table~\ref{tab:regions}. Here a vector is divided by the greatest common divisor of its entries, and repetitions within a target row are omitted. This check uses neither a list of extreme rays nor a test for the dimension of a cone.

\begin{lem}\label{transfer}
Suppose a finite list of regions includes the whole product, and regions earlier on the list have already been excluded. A further region can be excluded in any of the following ways.
\begin{enumerate}
\item A point of $\Z^3\setminus P$ belongs to the inner half-spaces of all its allowed planes.
\item A calculation as in Proposition~\ref{replay} excludes the product of the normalized slices of the cones.
\item Both parts of \eqref{eq:two} have already been excluded, or the entire region is a restriction of an earlier region.
\item A finite subdivision by \eqref{eq:two} takes each part, by a possibly different affine lattice automorphism of $P$, into an earlier region.
\end{enumerate}
In particular an ordering with one of these justifications at each step proves $w(K)\le B$ for all polytopes with contact set $P$.
\end{lem}
\begin{proof}
In the second case one may use the restrictions of Section~\ref{s:geometry} directly on any actual normals in the region. The starting slices include their boundaries, and all subsequent cuts are two-sided. The proof of Proposition~\ref{replay} then applies without an initial perturbation. The first case is impossible by definition of the contact set. The third follows from containment. In the last case an actual polytope gives an image of the same width and contact set in the indicated earlier region. This contradicts the induction hypothesis.
\end{proof}

\subsection{The finite subdivisions}
Table~\ref{tab:regions} records how Lemma~\ref{transfer} is applied. A restriction uses a region obtained by dropping one or more final cuts. The two entries under images count the regions and the parts into which they are divided before applying the symmetries. Only the last column calls for width estimates in ordinary space.

\begin{table}[ht]
\centering
\caption{How the whole range of planes is covered. A pair of numbers in the images column counts regions and parts, respectively.}\label{tab:regions}
\small
\begin{tabular}{@{}lrrrrr@{}}
\toprule
Set & Splits & Forced point & Restrictions & Images & Width estimates\\
\midrule
$P_{\rm pr}$  &4\,420&231&36&661 \enspace / \enspace 3\,663&3\,529\\
$P_{\rm oct}$ &1\,533&134&4&289 \enspace / \enspace 899&1\,111\\
$P_7$         &2\,535&10&0&127 \enspace / \enspace 1\,317&2\,399\\
$P_8$         &1\,161&0&0&36 \enspace / \enspace 1\,818&1\,126\\
\bottomrule
\end{tabular}
\end{table}

To obtain the required ordering, start at the whole product. For each region visit all the regions needed for its justification before entering it on the list. A visit to a region still being processed would invalidate the check. A region already on the list can be used any number of times. At a subdivision verify the two opposite signs of the same inequality. At an image check the determinant, the action on $P$, and every pulled-back inequality as in \eqref{eq:carry}. Counting regions along a longest chain of dependencies gives $221,135,144,113$, respectively. This verifies $7697$ inclusions under affine lattice automorphisms. As a second check one can form the order in reverse, repeatedly removing all regions whose justifications use only regions already removed. The four numbers above are also the respective numbers of rounds in this procedure.

\subsection{The numerical inequalities}
We describe how to check the last column of Table~\ref{tab:regions}. For the ordinary-space calculation make the same change of coordinates in all four cases,
\[
                        A(x,y,z)=(z,x+y+z,y).
\]
It is unimodular. Replace $p$ by $Ap$ and each cutting vector $v$ by $Av$ in \eqref{eq:two}. After normalization the first coordinate of a normal is determined by the last two, since the first coordinate of every transformed mark is either zero or one and both values occur. Use the entire polygons of \eqref{eq:poly}, clipped by precisely the successive signs for the given region. Start afresh with the cover of Lemma~\ref{spatial}. In particular, no estimate made on the way to any other region is needed.

\begin{table}[ht]
\centering
\caption{Data for the last four width estimates. Cells are counted before applying the individual plane restrictions. The last column counts the vertices of the supplied binary trees, including their leaves.}\label{tab:final}
\small
\begin{tabular}{@{}lrrrrrr@{}}
\toprule
Set & Cells & Directions & Sites & $g$ & Trees & Vertices\\
\midrule
$P_{\rm pr}$  &1\,217&37&68&256&3\,529&3\,321\,429\\
$P_{\rm oct}$ &1\,053&37&40&256&1\,111&1\,041\,437\\
$P_7$         &438&28&20&512&2\,399&2\,515\,075\\
$P_8$         &369&21&0&256&1\,126&1\,266\,494\\
\midrule
Total &&&&&8\,165&8\,144\,435\\
\bottomrule
\end{tabular}
\end{table}

Use the directions of Section~\ref{s:account} in the transformed coordinates. For each of the indicated sites outside $P$ apply \eqref{eq:out} if at most one row can exclude it strictly. For each changed polygon check that every other mark can be strictly on the inner side and apply \eqref{eq:back}. At the start all polygons count as changed. Compare widths by \eqref{eq:round} with $s=2^{28}$. Up to five rounds of the section operation on the eight smallest rounded widths are used, with new tests of sites and widths after each round. The level and the outer bounds for a polygon use the denominator $g$ in Table~\ref{tab:final}.

If these operations do not yet give a contradiction, follow the indicated cut \eqref{eq:two}, repeating the operations in both children. At a leaf one can use all directions in both orientations for up to twenty further rounds with $g=32768$. In any round when the polygons are unchanged we may stop refining and proceed to the next test. A region already excluded needs no further subdivision. An unresolved leaf invalidates the calculation.

\begin{prop}\label{fourbounds}
For each set in \eqref{eq:four}, every polytope with that contact set has width at most $1970/577$.
\end{prop}
\begin{proof}
Use the subdivisions supplied with Tables~\ref{tab:regions} and~\ref{tab:final}. The extreme ray test and the dual calculation each verify all forced points and inclusions in Table~\ref{tab:regions}. Starting each of the $8\,165$ width calculations at the full product for its region gives the following counts. The columns distinguish binary cuts from the three terminal conclusions that occur.
\[
\begin{array}{lrrrr}
 &\text{Cuts}&\text{Width bound}&\text{Forced point}&\text{Impossible row}\\ \hline
 P_{\rm pr}&1\,509\,328&833\,724&404&678\,729\\
 P_{\rm oct}&473\,393&257\,605&0&216\,899\\
 P_7&1\,138\,119&637\,303&0&503\,215\\
 P_8&572\,127&330\,125&0&243\,128\\ \hline
 &3\,692\,967&2\,058\,757&404&1\,641\,971
\end{array}
\]
Thus $7\,394\,099$ vertices need to be visited. The other vertices in Table~\ref{tab:final} lie below contradictions already obtained. In particular the number of terminal conclusions is $3\,692\,967+8\,165$, as each tree has one more leaf than cut. The checks in Proposition~\ref{replay} exclude every branch. Lemma~\ref{transfer} then excludes the entire range of normals for each contact set.
\end{proof}

\begin{proof}[Proof of Theorem~\ref{finite}]
An exception would have one of the four contact sets in \eqref{eq:four} up to an affine lattice automorphism, by Proposition~\ref{intermediate}. Width is invariant under this change of coordinates, so Proposition~\ref{fourbounds} rules out all four possibilities.
\end{proof}

\subsection{Conclusion of the proof}
\begin{proof}[Proof of Theorem~\ref{gap}]
Consider the bounded hollow polytopes of width greater than $B$ having a mark on each facet. If there is one with at least five facets, choose one with the largest number of facets. The number is at most eight by Lemma~\ref{maximal}. By Lemma~\ref{split} the chosen marks must be its only lattice points. Its width is then at most $B$ by Theorem~\ref{finite}, a contradiction. Thus every such polytope is a tetrahedron. A further lattice point in any of them would again give at least five facets by Lemma~\ref{split}. An inclusion-maximal hollow body of width greater than $B$ is itself one of these polytopes by Lemma~\ref{maximal}.
\end{proof}

\begin{proof}[Proof of Theorem~\ref{main}]
Suppose a hollow body has width greater than $W$. Lemma~\ref{maximal} places it in a bounded hollow polytope with a mark on every facet. Since $W>B$, the preceding argument forces this polytope to be a tetrahedron. But Theorem~\ref{tet} with $\lambda=W$ now produces a hollow polytope with a mark on each of at least five facets and with width greater than $W$. This contradicts the same argument. Together with the tetrahedron of Proposition~\ref{lower} we obtain
\[
                              \Flt(3)=2+\sqrt2 .\qedhere
\]
\end{proof}

\appendix
\section{The contact sets and the individual checks}\label{app:list}

In Tables~\ref{tab:five}--\ref{tab:eight} adjoin the displayed points to $U=\{0,e_1,e_2,e_3\}$. The number $j$ is local to each table. A pair $e_i,b$ records an outer width at most $b$ in the original direction $e_i$ under the assumption $w(K)>B$. A named set is identified up to affine lattice equivalence. The last two columns count products and vertices of the supplied binary trees, including leaves. For the four sets in Figure~\ref{fig:four} we count the products in the last column of Table~\ref{tab:regions}. 

\begin{contacttable}
\centering
\caption{Five contacts.}\label{tab:five}
\small\setlength{\tabcolsep}{3pt}\renewcommand{\arraystretch}{1.03}
\begin{tabular*}{\linewidth}{@{\extracolsep{\fill}}rlcrr@{}}
\toprule
$j$ & $P\setminus U$ & Bound or type & Products & Vertices\\
\midrule
1 & $(1,1,0)$ &  & $2\,623$ & $4\,207\,907$ \\
2 & $(1,1,1)$ &  & $1\,187$ & $1\,313\,157$ \\
3 & $(1,2,1)$ &  & $444$ & $76\,474$ \\
4 & $(1,3,1)$ &  & $1$ & $3\,879$ \\
5 & $(1,4,1)$ &  & $1$ & $433$ \\
6 & $(2,3,1)$ &  & $1$ & $7\,233$ \\
7 & $(2,5,1)$ &  & $1$ & $9$ \\
8 & $(3,4,1)$ &  & $1$ & $17$ \\
9 & $(3,5,1)$ & $e_3,\ 23/7$ &  &  \\
10 & $(3,7,1)$ & $e_3,\ 34/15$ &  &  \\
11 & $(5,8,1)$ & $e_3,\ 83/45$ &  &  \\
\bottomrule
\end{tabular*}
\end{contacttable}

\begin{contacttable}
\centering
\caption{Six contacts.}\label{tab:six}
\small\setlength{\tabcolsep}{3pt}\renewcommand{\arraystretch}{1.03}
\begin{tabular*}{\linewidth}{@{\extracolsep{\fill}}rlcrr@{}}
\toprule
$j$ & $P\setminus U$ & Bound or type & Products & Vertices\\
\midrule
1 & $(-13,1,5)\, (-8,1,3)$ & $e_2,\ 83/45$ &  &  \\
2 & $(-13,1,5)\, (-1,0,1)$ & $e_2,\ 83/45$ &  &  \\
3 & $(-10,1,3)\, (-7,1,2)$ & $e_2,\ 34/15$ &  &  \\
4 & $(-10,1,3)\, (-1,0,1)$ & $e_2,\ 34/15$ &  &  \\
5 & $(-8,1,3)\, (-5,1,2)$ & $e_2,\ 23/7$ &  &  \\
6 & $(-8,1,3)\, (-3,1,1)$ & $e_2,\ 23/7$ &  &  \\
7 & $(-8,1,3)\, (-1,0,1)$ & $e_2,\ 22/7$ &  &  \\
8 & $(-7,1,2)\, (-4,1,1)$ &  & $1$ & $7$ \\
9 & $(-7,1,2)\, (-3,1,1)$ &  & $1$ & $7$ \\
10 & $(-7,1,2)\, (-1,0,1)$ &  & $1$ & $9$ \\
11 & $(-7,1,3)\, (-1,0,1)$ &  & $1$ & $17$ \\
12 & $(-5,1,1)\, (-4,1,1)$ &  & $1$ & $449$ \\
13 & $(-5,1,1)\, (-1,0,1)$ &  & $1$ & $2\,005$ \\
14 & $(-5,1,2)\, (-3,1,1)$ &  & $1$ & $25\,103$ \\
15 & $(-5,1,2)\, (-1,0,1)$ &  & $1$ & $30\,525$ \\
16 & $(-4,1,1)\, (-3,1,1)$ &  & $49$ & $5\,713$ \\
17 & $(-4,1,1)\, (-1,0,1)$ &  & $26$ & $3\,674$ \\
18 & $(-3,1,1)\, (-2,1,1)$ &  & $172$ & $413\,518$ \\
19 & $(-3,1,1)\, (-1,0,1)$ &  & $181$ & $427\,085$ \\
20 & $(-2,1,1)\, (-1,0,1)$ &  & $286$ & $5\,110\,968$ \\
21 & $(-1,0,1)\, (-1,1,0)$ & $P_{\rm pr}$ & $3\,529$ & $3\,321\,429$ \\
22 & $(-1,0,1)\, (0,-1,1)$ & $P_{\rm oct}$ & $1\,111$ & $1\,041\,437$ \\
\bottomrule
\end{tabular*}
\end{contacttable}

\begin{contacttable}
\centering
\caption{Seven contacts.}\label{tab:seven}
\small\setlength{\tabcolsep}{3pt}\renewcommand{\arraystretch}{1.03}
\begin{tabular*}{\linewidth}{@{\extracolsep{\fill}}rlcrr@{}}
\toprule
$j$ & $P\setminus U$ & Bound or type & Products & Vertices\\
\midrule
1 & $(-13,1,5)\, (-8,1,3)\, (-5,1,2)$ & $e_2,\ 83/45$ &  &  \\
2 & $(-10,1,3)\, (-7,1,2)\, (-3,1,1)$ & $e_2,\ 34/15$ &  &  \\
3 & $(-8,1,3)\, (-5,1,2)\, (-3,1,1)$ & $e_2,\ 22/7$ &  &  \\
4 & $(-7,1,2)\, (-4,1,1)\, (-3,1,1)$ &  & $1$ & $9$ \\
5 & $(-7,1,2)\, (-4,1,1)\, (-1,0,1)$ &  & $1$ & $5$ \\
6 & $(-5,1,1)\, (-4,1,1)\, (-1,0,1)$ &  & $1$ & $229$ \\
7 & $(-5,1,2)\, (-3,1,1)\, (-2,1,1)$ &  & $16$ & $47\,920$ \\
8 & $(-4,1,1)\, (-3,1,1)\, (-1,0,1)$ &  & $11$ & $8\,835$ \\
9 & $(-3,1,1)\, (-2,1,1)\, (-1,0,1)$ &  & $27$ & $1\,372\,257$ \\
10 & $(-2,1,1)\, (-1,0,1)\, (-1,1,0)$ & $P_7$ & $2\,399$ & $2\,515\,075$ \\
\bottomrule
\end{tabular*}
\end{contacttable}

\begin{contacttable}
\centering
\caption{Eight contacts.}\label{tab:eight}
\small\setlength{\tabcolsep}{3pt}\renewcommand{\arraystretch}{1.03}
\begin{tabular*}{\linewidth}{@{\extracolsep{\fill}}rlcrr@{}}
\toprule
$j$ & $P\setminus U$ & Bound or type & Products & Vertices\\
\midrule
1 & $(-13,1,5)\, (-8,1,3)\, (-5,1,2)\, (-1,0,1)$ & $e_2,\ 83/45$ &  &  \\
2 & $(-10,1,3)\, (-7,1,2)\, (-3,1,1)\, (-1,0,1)$ & $e_2,\ 34/15$ &  &  \\
3 & $(-8,1,3)\, (-5,1,2)\, (-3,1,1)\, (-1,0,1)$ & $e_2,\ 3$ &  &  \\
4 & $(-7,1,2)\, (-4,1,1)\, (-3,1,1)\, (-1,0,1)$ &  & $1$ & $1$ \\
5 & $(-5,1,1)\, (-4,1,1)\, (-1,0,1)\, (-1,1,0)$ &  & $1$ & $59$ \\
6 & $(-5,1,2)\, (-3,1,1)\, (-2,1,1)\, (-1,0,1)$ &  & $1$ & $111\,919$ \\
7 & $(-4,1,1)\, (-3,1,1)\, (-1,0,1)\, (-1,1,0)$ &  & $1$ & $7\,313$ \\
8 & $(-3,1,1)\, (-2,1,1)\, (-1,0,1)\, (-1,1,0)$ & $P_8$ & $1\,126$ & $1\,266\,494$ \\
9 & $(-2,1,1)\, (-1,0,1)\, (-1,1,0)\, (-1,1,1)$ & $\text{cube}$ &  &  \\
\bottomrule
\end{tabular*}
\end{contacttable}

In the last row of Table~\ref{tab:eight}, $(x,y,z)\mapsto(x+y+z,y,z)$ gives the ordinary cube of Proposition~\ref{cube}. The totals over all four tables are $13\,207$ products and $21\,321\,171$ vertices. The comparisons between regions in Table~\ref{tab:regions} are counted separately.

\section*{Supplementary material}
The accompanying supplement contains the subdivisions, the verification programs and a guide to the calculations in Lemma~\ref{path}, Section~\ref{s:catalog} and Tables~\ref{tab:totals}--\ref{tab:final}. It also includes independent calculations of the matrix inequalities, the example in Section~\ref{s:short} and the inclusions under affine symmetries.

\section*{AI use declaration}
OpenAI Codex contributed to the proofs involving facet splitting and deformation \mbox{(Sections~\ref{s:reduce}--\ref{s:deform})}, lattice indices, incidences, centroid estimates and averaging \mbox{(Sections~\ref{s:index}--\ref{s:translate})}, enumeration and the three-plank argument \mbox{(Sections~\ref{s:catalog}--\ref{s:cube})}, and subdivisions using sections, lattice points and symmetries \mbox{(Sections~\ref{s:geometry}--\ref{s:finish})}. It also helped draft and revise the manuscript, prepare the figures, and write the verification code.

\par\penalty0
\begin{samepage}

\end{samepage}
\end{document}